\documentclass[11pt,reqno]{amsart}
\usepackage[T1]{fontenc}
\usepackage[utf8]{inputenc}
\usepackage[english]{babel}
\usepackage{lmodern}
\usepackage{microtype, comment}
\usepackage{tikz-cd}
\usetikzlibrary{arrows.meta,decorations.markings}

\usepackage[
  letterpaper,
  left=1.25in,
  right=1.25in,
  top=1in,
  bottom=1in
]{geometry}

\usepackage{mathtools}
\usepackage{amssymb, bbm, etoolbox, dsfont}
\numberwithin{equation}{section}

\usepackage{graphicx}

\usepackage{xcolor}
\usepackage{shuffle}
\usepackage{adjustbox}

\definecolor{LinkBlue}{HTML}{1F4E79}
\definecolor{CiteGreen}{HTML}{2E6B4F}
\definecolor{URLPurple}{HTML}{7030A0}
\definecolor{Link}{HTML}{700404}

\usepackage{hyperref}
\hypersetup{
  colorlinks=true,
  allcolors=Link
}

\usepackage[nameinlink,capitalise,noabbrev]{cleveref}

\hypersetup{
  pdftitle={p-adic Hodge-theoretic multiple zeta values},
  pdfauthor={Takuei ASAI},
  pdflang={en}
}

\theoremstyle{plain}
\newtheorem{theorem}{Theorem}[subsection]
\newtheorem*{theorem*}{Theorem}
\newtheorem{lemma}[theorem]{Lemma}
\newtheorem{proposition}[theorem]{Proposition}
\newtheorem*{proposition*}{Proposition}
\newtheorem{corollary}[theorem]{Corollary}
\newtheorem{conjecture}[theorem]{Conjecture}

\theoremstyle{definition}
\newtheorem{definition}[theorem]{Definition}
\newtheorem*{definition*}{Definition}
\newtheorem{example}[theorem]{Example}

\newtheoremstyle{numparstyle}
  {}{}                         % Default space above and below
  {\normalfont}                % Body font
  {0pt}                        % No indentation
  {\bfseries}                  % Bold heading
  {.}                          % Period after heading
  { }                          % Space before body
  {\thmnumber{#2}\thmnote{ #3}}  % Number and optional title

\theoremstyle{numparstyle}
\newtheorem{numpar}[theorem]{}

\numberwithin{equation}{theorem}

\crefname{numpar}{paragraph}{paragraphs}
\Crefname{numpar}{Paragraph}{Paragraphs}
\Crefname{lemma}{Lemma}{Lemmata}

\theoremstyle{remark}
\newtheorem{remark}[theorem]{Remark}

\newcommand{\fixthmref}[1]{%
  \AddToHook{env/#1/begin}{\crefalias{theorem}{#1}}%
}

\forcsvlist{\fixthmref}{%
  lemma,proposition,corollary,conjecture,definition,%
  example,assumption,numpar,remark%
}

\makeatletter
\let\original@seccntformat\@seccntformat

\renewcommand{\@seccntformat}[1]{%
  \ifcsname boldnumber@#1\endcsname
    \protect\textup{\protect\bfseries
      \csname the#1\endcsname
      \protect\@secnumpunct}%
  \else
    \original@seccntformat{#1}%
  \fi
}

\let\boldnumber@subsection\@empty
\let\boldnumber@subsubsection\@empty
\patchcmd{\th@remark}{\itshape}{\bfseries}{}{}
\makeatother
\patchcmd{\subsubsection}{\itshape}{\bfseries}{}{}

\newcommand{\Z}{\mathds{Z}}
\newcommand{\Q}{\mathds{Q}}
\newcommand{\R}{\mathds{R}}
\newcommand{\C}{\mathds{C}}

\newcommand{\B}{\mathds{B}}
\newcommand{\Etil}{\widetilde{\mathds{E}}}
\newcommand{\F}{\mathds{F}}
\newcommand{\Bdr}{\mathds{B}_\mathrm{dR}}
\newcommand{\Bcr}{\mathds{B}_\mathrm{cris}}
\newcommand{\Pmot}{\mathds{P}^{\mathrm{mot}}}
\newcommand{\Pmotph}{\mathds{P}^{\mathrm{mot}}_{p\mathrm{H}}}

\newcommand{\Gm}{\mathbf{G}_{\mathrm{m}}}
\newcommand{\integ}{\mathcal{O}}
\newcommand{\zetaalg}{\mathfrak{Z}}
\newcommand{\zetamot}{\mathfrak{Z}^{\mathrm{mot}}}
\newcommand{\zetamotph}{\mathfrak{Z}^{\mathrm{mot}}_{\pH}}

\newcommand{\ab}{\mathrm{ab}}

\newcommand{\Autts}{\mathop{\underline{\mathrm{Aut}}}^{\otimes}\nolimits}
\newcommand{\can}{\mathrm{can}}

\newcommand{\compd}[1]{\mathrm{c}_{{#1}}}
\newcommand{\comptensor}{\mathbin{\widehat{\otimes}}}
\newcommand{\cris}{\mathrm{cris}}

\newcommand{\bkf}{\mathrm{f}}
\newcommand{\bti}{\mathrm{Bti}}
\newcommand{\dch}{\mathtt{dch}}
\newcommand{\dR}{\mathrm{dR}}
\newcommand{\dieu}{\mathrm{D}}
\newcommand{\et}{\mathrm{\acute{e}t}}
\newcommand{\fgt}{\mathrm{fgt}}

\newcommand{\Fil}{\mathrm{Fil}}
\newcommand{\homol}{\mathrm{H}}
\newcommand{\id}{\mathrm{id}}

\newcommand{\indx}[1]{\underline{#1}}

\newcommand{\Isomts}{\mathop{\underline{\mathrm{Isom}}}^{\otimes}\nolimits}
\newcommand{\cat}[1]{\mathcal{#1}}
\newcommand{\gr}{\mathrm{gr}}
\newcommand{\loc}{\mathrm{loc}}
\newcommand{\lra}{\longrightarrow}
\newcommand{\mtgcris}{{}^\mathrm{mt}\mathbf{G}^{\cris}}

\newcommand{\mot}{\mathrm{mot}}

\newcommand{\motgalp}[1]{\mathbf{G}^{p\text{-}\mathrm{\acute{e}t}}_{\mathbf{MT}(#1)_{\Q_p}}}

\newcommand{\hdrs}[2]{{{}_{#1}\mathcal{H}^{\mathrm{dR}}_{#2}}}

\newcommand{\hpets}[2]{{{}_{#1}\mathcal{H}^{p\text{-}\mathrm{\acute{e}t}}_{#2}}}

\newcommand{\hmots}[2]{{{}_{#1}\mathcal{H}^{\mathrm{mot}}_{#2}}}
\newcommand{\hplaces}[2]{{{}_{#1}\mathcal{H}^{\placeholder}_{#2}}}

\newcommand{\pedrs}[2]{{{}_{#1}\mathfrak{P}^{\mathrm{dR}}_{#2}}}

\newcommand{\peplaces}[2]{{{}_{#1}\mathfrak{P}^{\placeholder}_{#2}}}

\newcommand{\pidrs}[2]{{{}_{#1}\Pi^{\mathrm{dR}}_{#2}}}

\newcommand{\pipets}[2]{{{}_{#1}\Pi^{p\text{-}\mathrm{\acute{e}t}}_{#2}}}
\newcommand{\pirigs}[2]{{{}_{#1}\Pi^{\mathrm{rig}}_{#2}}}

\newcommand{\piplaces}[2]{{{}_{#1}\Pi^{\placeholder}_{#2}}}

\newcommand{\hbetti}{\mathcal{H}^{\mathrm{Bti}}}
\newcommand{\hbettioi}{{}_0\mathcal{H}^{\mathrm{Bti}}_1}

\newcommand{\hdr}{\mathcal{H}^{\mathrm{dR}}}
\newcommand{\hdroi}{{}_0\mathcal{H}^{\mathrm{dR}}_1}
\newcommand{\hdroo}{{}_0\mathcal{H}^{\mathrm{dR}}_0}

\newcommand{\hlet}{\mathcal{H}^{\ell\text{-}\mathrm{\acute{e}t}}}

\newcommand{\hpetoi}{{}_0\mathcal{H}^{p\text{-}\mathrm{\acute{e}t}}_1}
\newcommand{\hpetoo}{{}_0\mathcal{H}^{p\text{-}\mathrm{\acute{e}t}}_0}

\newcommand{\hmot}{\mathcal{H}^{\mathrm{mot}}}
\newcommand{\hmotoi}{{}_0\mathcal{H}^{\mathrm{mot}}_1}

\newcommand{\pibetti}{\pi_1^{\mathrm{Bti}}}
\newcommand{\pibettioi}{{}_0\Pi^{\mathrm{Bti}}_1}
\newcommand{\pibettioo}{{}_0\Pi^{\mathrm{Bti}}_0}

\newcommand{\pidr}{\pi_1^{\mathrm{dR}}}
\newcommand{\pidroi}{{}_0\Pi^{\mathrm{dR}}_1}
\newcommand{\pidroo}{{}_0\Pi^{\mathrm{dR}}_0}

\newcommand{\pilet}{\pi_1^{\ell\text{-}\mathrm{\acute{e}t}}}

\newcommand{\piletoo}{{}_0\Pi^{\ell\text{-}\mathrm{\acute{e}t}}_0}
\newcommand{\pipetoi}{{}_0\Pi^{p\text{-}\mathrm{\acute{e}t}}_1}
\newcommand{\pipetoo}{{}_0\Pi^{p\text{-}\mathrm{\acute{e}t}}_0}

\newcommand{\pitop}{\pi_1^{\mathrm{top}}}

\newcommand{\pebetti}{\mathfrak{p}^{\mathrm{Bti}}}

\newcommand{\pedr}{\mathfrak{p}^{\mathrm{dR}}}

\newcommand{\pepet}{\mathfrak{p}^{p\text{-}\mathrm{\acute{e}t}}}
\newcommand{\pelet}{\mathfrak{p}^{\ell\text{-}\mathrm{\acute{e}t}}}

\newcommand{\pemot}{\mathfrak{p}^{\mathrm{mot}}}

\newcommand{\pD}{{p\mathrm{D}}}
\newcommand{\pH}{{p\mathrm{H}}}
\newcommand{\pF}{{p\mathrm{F}}}
\newcommand{\projsp}{\mathbf{P}}

\newcommand{\realb}{\mathrm{R}^{\mathrm{Bti}}}
\newcommand{\realdr}{\mathrm{R}^{\mathrm{dR}}}
\newcommand{\reall}{\mathrm{R}^{\ell\text{\textrm{-}}\mathrm{\acute{e}t}}}
\newcommand{\realp}{\mathrm{R}^{p\text{\textrm{-}}\mathrm{\acute{e}t}}}
\newcommand{\realltil}{\widetilde{\mathrm{R}}^{\ell\text{\textrm{-}}\mathrm{\acute{e}t}}}
\newcommand{\realptil}{\widetilde{\mathrm{R}}^{p\text{\textrm{-}}\mathrm{\acute{e}t}}}
\newcommand{\realpext}[1]{\widetilde{\mathrm{R}}^{p\text{\textrm{-}}\mathrm{\acute{e}t}}_{{#1}}}
\newcommand{\rig}{\mathrm{rig}}
\newcommand{\tangzero}{\overrightarrow{01}}
\newcommand{\tangone}{\overrightarrow{10}}
\newcommand{\tripod}[1][]{\projsp^1_{#1}\setminus\{0,1,\infty\}}
\newcommand{\tuni}{\mathds{1}}

\newcommand{\DMgm}{\mathbf{DM}_{\mathrm{gm}}}
\newcommand{\grRep}{\mathbf{grRep}}

\newcommand{\grvect}{\mathbf{grVect}}
\newcommand{\Ind}{\mathbf{Ind}}
\newcommand{\lie}[1]{\mathfrak{#1}}

\newcommand{\MT}{\mathbf{MT}}

\newcommand{\peralg}{\mathds{P}}
\newcommand{\Pro}{\mathbf{Pro}}
\newcommand{\Rep}{\mathbf{Rep}}
\newcommand{\mtRep}{{}^{\mathrm{mt}}\mathbf{Rep}}

\newcommand{\placeholder}{\star}
\newcommand{\Vect}{\mathbf{Vect}}
\newcommand{\vect}{\mathbf{Vect}}
\newcommand{\lwoj}{{\ell\mathrm{W}}}
\newcommand{\pwoj}{{p\mathrm{W}}}

\DeclareMathOperator{\coeff}{coeff}

\DeclareMathOperator{\Ext}{Ext}
\DeclareMathOperator{\Gal}{Gal}

\DeclareMathOperator{\Grp}{Grp}
\DeclareMathOperator{\Hom}{Hom}

\DeclareMathOperator{\Ker}{Ker}
\DeclareMathOperator*{\fibprod}{\times}

\DeclareMathOperator{\Prim}{Prim}

\DeclareMathOperator{\Spec}{Spec}

\DeclareMathOperator{\Sym}{Sym}
\DeclareMathOperator*{\tensor}{\otimes}

\makeatletter
\newsavebox{\@brx}
\newcommand{\llangle}[1][]{\savebox{\@brx}{\(\m@th{#1\langle}\)}%
  \mathopen{\copy\@brx\mkern2mu\kern-0.9\wd\@brx\usebox{\@brx}}}
\newcommand{\rrangle}[1][]{\savebox{\@brx}{\(\m@th{#1\rangle}\)}%
  \mathclose{\copy\@brx\mkern2mu\kern-0.9\wd\@brx\usebox{\@brx}}}
\makeatother

\title[$p$-adic Hodge-theoretic multiple zeta values]{$p$-adic Hodge-theoretic multiple zeta values}
\author[Takuei ASAI]{Takuei ASAI}
\address{Graduate School of Mathematical Sciences, The University of Tokyo, 3-8-1 Komaba, Meguro-ku, Tokyo 153-8914, Japan}
\email{takuei-asai@g.ecc.u-tokyo.ac.jp}
\date{}

\begin{document}

% In amsart, put the abstract BEFORE \maketitle.
\begin{abstract}
Fix an odd prime $p$. We construct $p$-adic Hodge-theoretic analogs of multiple zeta values in Fontaine's $p$-adic period ring $\Bcr^+$. These values reduce to Furusho's values under a canonical projection, and their Galois and Frobenius actions can be described in terms of the values of Wojtkowiak and Deligne, respectively. We further prove that the $p$-adic Hodge-theoretic version of Grothendieck's period conjecture for mixed Tate motives over $\Z$ holds if and only if $L_p(n, \omega^{1-n}) \neq 0$ for every odd integer $n \geq 3$, where $L_p$ denotes the Kubota--Leopoldt $p$-adic $L$-function and $\omega$ the Teichmüller character. In particular, the conjecture holds for every odd regular prime $p$.
\end{abstract}

\maketitle

\tableofcontents

\section{Introduction}\label{sec:Introduction}
\addtocontents{toc}{\protect\setcounter{tocdepth}{1}}
Periods, as described by Kontsevich and Zagier in \cite{konzagi2001periods}, form an important class of numbers in modern number theory. While periods admit an algebro-geometric interpretation, they contain numerous arithmetically interesting constants known to be or conjectured to be transcendental. Among them are \emph{multiple zeta values}
\[\zeta(k_1,\dots,k_m) = \sum_{0 < n_1 < \cdots < n_m} \frac{1}{n_1^{k_1}\cdots n_m^{k_m}} \quad (k_1,\dots,k_{m-1}\geq 1, k_m>1).\]
From the motivic point of view, they arise as the matrix coefficients of the comparison isomorphism between Betti and de Rham realizations of mixed Tate motives over $\Z$, which was intensively studied by such authors as Deligne, Goncharov, and Brown.

The $\ell$-adic and $p$-adic variants of multiple zeta values have been defined by several authors, including Deligne \cite{Deligne2002AWS}, Furusho \cite{furusho2004p}, and Wojtkowiak \cite{wojtkowiak2004ladic}. They are defined as coefficients of certain noncommutative formal power series in two variables, called \emph{associators}. 

Furusho's $p$-adic multiple zeta values $\zeta_\pF(\indx{k})$ are encoded in the \emph{$p$-adic Drinfeld associator} $\Phi_{\pF}$, and Deligne's $p$-adic multiple zeta values $\zeta_\pD(\indx{k})$ in the \emph{Deligne associator} $\Phi_\pD$. For each $\sigma \in G_{\Q} = \Gal(\overline{\Q}/\Q)$, we have the \emph{$p$-adic Ihara associator} $\Phi^\sigma_\pwoj$, which assembles Wojtkowiak's $p$-adic multiple zeta values $\zeta_{\pwoj}^\sigma(\indx{k})$ with respect to $\sigma$. Fixing embeddings $\overline{\Q} \lra \C$ and $\overline{\Q} \lra \overline{\Q_p}$, we define the associator $\Phi_\pH$ for our $p$-adic Hodge multiple zeta values $\zeta_{\pH}(\indx{k})$, and call it the \emph{$p$-adic Hodge associator}. Four variants of multiple zeta values for an index $(k_1,\dots,k_m)$ are defined as $(-1)^m$ times the coefficient of $Y_0^{k_m-1}Y_1 \cdots Y_0^{k_1-1}Y_1$ in the corresponding associator. 

\begin{theorem*}
  Let $p$ be an odd prime.
  \begin{enumerate}
    \item \emph{(\cref{def:MotivicpHMZV,prop:TwoMotivicMZVIsomorphic})} The family of elements $\zeta_\pH(\indx{k})$ of $\Bcr^+$ satisfies motivic relations.

    \item \emph{(\cref{thm:pHMZVReducesToFurushopMZV})} There exists a surjection of algebras
    $\nu \colon \Bcr^+ \lra \breve{\Q}_p = \widehat{\Q_p^\mathrm{ur}}$ (\cref{par:BreveQpQuotient}) such that $\nu(\zeta_{\pH}(\indx{k})) = \zeta_{\pF}(\indx{k})$.

    \item \emph{(\cref{prop:RelationWojtkowiakpHMZV,prop:DelignepMZVAndpHMZV})} The Galois action and Frobenius action on the values $\zeta_\pH(\indx{k})$ are described by identities involving Wojtkowiak's and Deligne's $p$-adic multiple zeta values, respectively.
  \end{enumerate}
\end{theorem*}

For example, in depth one, the formulae of (3) reduce to
\begin{align*}
  &\sigma(\zeta_\pH(k)) - \zeta_\pH(k) = t^k \zeta_\pwoj^\sigma(k),\quad
  \phi(\zeta_\pH(k)) - p^k\zeta_\pH(k)= -p^k\zeta_\pD(k),
\end{align*}
where $\sigma \in G_{\Q_p}$ and $\phi$ denotes the Frobenius endomorphism of $\Bcr$. As an application, we can explicitly compute some ``error terms'' in identities of Wojtkowiak's multiple zeta values using our $p$-adic Hodge multiple zeta values; see \cref{example:pHMZVComputation} (3).

Let us give some historical remarks. The idea of lifting $p$-adic multiple zeta values to $\Bcr$ is not completely new, and it seems that it was floating in the air. For example, Furusho suggests the study of $\Bcr$-valued multiple polylogarithms in \cite[shortly after Definition 2.32]{furushotannakian}, with the expectation that such values would unify Wojtkowiak's and his multiple polylogarithms, and Jarossay also mentions the lift of $p$-adic multiple zeta values in Fontaine's ring $\Bdr$ \cite[5.2.1]{Jarrosay}. We also found some survey papers by Yasuda as well as Yamashita expressing the idea of such lifting.

We moreover take the theorem above a step further, and prove the results concerning the algebraic independence of those values. The $p$-adic Hodge multiple zeta values arise as periods of mixed Tate motives over $\Z$ via $p$-adic Hodge theory. As pointed out by André \cite[Example 3.4]{andre2025observability}, polynomial relations among $p$-adic Hodge-theoretic periods of algebraic varieties need not be of motivic origin. For mixed Tate motives over $\Z$, however, we obtain the following criterion, whose precise statement is given in \cref{thm:GrothendieckPeriodConjectureForpAdicHodgePeriods}.

\begin{theorem*}
  Fix an odd prime $p$. The polynomial relations among $p$-adic Hodge-theoretic periods of mixed Tate motives over $\Z$ are exhausted by motivic ones if and only if $L_p(2k+1, \omega^{-2k})$ is nonzero for every $k\geq 1$, where $\omega$ denotes the Teichmüller character, and $L_p$ denotes the Kubota--Leopoldt $p$-adic $L$-function. 
  
  The latter condition is known to hold for every odd regular prime $p$, e.g., $p=31, 41$. In this case, the $\Q_p$-algebra of $p$-adic Hodge multiple zeta values is freely generated by the values $\zeta_\pH(\indx{k})$ indexed by Lyndon words on $\{3 \prec 2\}$.
\end{theorem*}

While completing this paper, we were astonished to witness a modern Prometheus bound the dimensions of the spaces of classical multiple zeta values from below by precisely the numbers conjectured by Zagier, bringing to humanity a new theory named \emph{arithmetic tensor geometry} \cite{OAI}. Within days, the fire had reached our own work. Drawing on this theory, Davidson \cite{hexagon:2612.02000v1} announced a proof of the algebraic independence of the Kubota--Leopoldt $p$-adic $L$-values at odd integers greater than one. If his argument and the comparison results on which it relies are confirmed, our theorem implies that all polynomial relations over $\Q_p$ among the $p$-adic Hodge-theoretic periods of mixed Tate motives over $\Z$ are of motivic origin for every odd prime $p$.

%\subsection*{Strategy}
Let us briefly explain the strategy. The crucial input for our work is the comparison isomorphism between the de Rham and the $p$-adic étale realizations of motives constructed by Déglise and Nizioł \cite{degniz}. It enables us to treat $p$-adic periods by means of Tannakian formalism. In particular, thanks to the theory of motivic fundamental groups developed by Deligne and Goncharov \cite{delgon}, we immediately obtain an isomorphism between the de Rham and the $p$-adic étale fundamental groups, which systematically produces the $p$-adic Hodge-theoretic version of multiple zeta values. Then, it follows directly from the construction that these values satisfy motivic relations. The relations to other $p$-adic variants are obtained by essentially the same Tannakian argument involving various associators as in \cite{furushotannakian}. 

The proof of the algebraic independence is inspired by Ayoub's work \cite{ayoub2015version} on a relative version of the Kontsevich--Zagier conjecture. In his work, numerical periods are replaced by functional periods, that is, period functions obtained from algebraic families of varieties. He constructs a motivic lift of these functions equipped with an action of the relative motivic Galois group, and the algebra of motivic functional periods is a torsor under it. On the other hand, since the functional periods satisfy differential equations of Picard--Fuchs type, the topological fundamental group of the base variety acts on them via analytic continuation. The pivotal argument consists of two steps: construct a map from the fundamental group to the motivic Galois group compatible with the realization morphism of the motivic functional periods, and prove the Zariski density of its image in the motivic Galois group. Once these are established, a standard scheme-theoretic argument forces the realization morphism to be injective.

In our situation, the topological fundamental group is replaced by the local Galois group $G_{\Q_p}$, and we can construct a morphism from it to the motivic Galois group of mixed Tate motives over $\Z$. Via the Tannakian formalism, the required Zariski density is translated into the injectivity of maps between the first extension groups of certain Tannakian categories, which can be identified with the localization maps
\[\homol^1_{\et,\bkf}(\Spec \Z[1/p], \Q_p(n)) \lra \homol^1_{\et,\bkf}(\Spec \Q_p, \Q_p(n)).\]
The assertion that these localization maps are injective is known as \emph{Schneider's conjecture (for $\Q$, $p$, and $n$)} \cite{schneider}. This conjecture is equivalent to the nonvanishing of the Kubota--Leopoldt $p$-adic $L$-values at odd integers greater than one.

This paper is organized as follows. In \cref{sec:Preliminaries}, we recall basic notions and their properties necessary to prove our main theorems. \cref{subsec:TannakianCat,subsec:GeneralitiesMTCat} cover the Tannakian formalism, and \cref{subsec:GalRep} recalls the theory of $p$-adic Galois representations and Fontaine's $p$-adic periods. \cref{subsec:SpecificMTCat} introduces three categories which are central to the proof of the algebraic independence. \cref{subsec:Prounipotent,subsec:ComplexMotivicMZV} prepare for the definition of our $p$-adic Hodge multiple zeta values. \cref{sec:main} presents our main results. In \cref{subsec:pHMZV}, we introduce the $p$-adic Hodge multiple zeta values, and study their basic properties.
 \cref{subsec:RelationtoWojtkowiak,subsec:RelationtoFurushoDeligne} use prounipotent fundamental groups to relate these values to other $p$-adic multiple zeta values. \cref{subsec:AlgebraicIndependence} proves the equivalence of the corresponding version of Grothendieck's period conjecture for $p$-adic Hodge-theoretic periods of mixed Tate motives over $\Z$ and the nonvanishing of Kubota--Leopoldt $L$-values at odd integers greater than 1.

\subsection*{Notation and conventions}
All rings are assumed to be associative, unital, and commutative, unless explicitly specified as ``non-commutative.''

\subsection*{AI disclosure}
ChatGPT (OpenAI) generated the figure in \cref{par:BettiFundamentalGroupOfProjectiveLineMinusFinitePoints} and suggested the proof of \cref{lem:TwoFrobeniiAgree}. Otherwise, the author used generative AI to search for relevant literature, identify mathematical, typographical, and grammatical errors, and polish sentences. The author takes responsibility for any error in this paper.

\subsection*{Acknowledgments} I am deeply grateful to my supervisor, Professor Tomoyuki Abe, for introducing me to the wonderland of motives, for his insightful advice and careful reading of the manuscript, and for his warm encouragement throughout the writing of this paper. I would also like to express my gratitude to Professor Kenichi Bannai for his advice.

\addtocontents{toc}{\protect\setcounter{tocdepth}{2}}
\section{Preliminaries}\label{sec:Preliminaries}
\subsection{Tannakian categories}\label{subsec:TannakianCat}
Throughout this section, $k$ denotes a field of characteristic zero. We recall basic notions and facts concerning the theory of Tannakian categories. Detailed expositions can be found in \cite{delmil} and \cite{milnetannaka}.

\begin{numpar}\label{par:IsomTorsorCoordinateRing}
  Let $\cat{T}$ be a small Tannakian category over $k$, and let $\omega_0$, $\omega_1$ be two fiber functors over some nonzero $k$-algebra $A$. The isomorphism torsors and automorphism groups are denoted by $\Isomts_{\cat{T}}(\omega_0, \omega_1)$ and $\Autts_{\cat{T}}(\omega_0)$, respectively.
  The coordinate ring of the isomorphism torsor $\Isomts_{\cat{T}}(\omega_0, \omega_1)$ has the following explicit description; see \cite[\S 2.2]{brownnotes}.

  A \emph{matrix coefficient} in $\cat{T}$ is a triple $(M, x, y)$ consisting of an object $M$ of $\cat{T}$, $x \in \omega_0(M)$, and $y \in \omega_1(M)^\vee$. Let $T$ be the free $A$-module generated by all such triples, and let $R$ be the $A$-submodule of $T$ generated by the following elements:
  \begin{enumerate}
    \item For $\lambda, \lambda', \mu, \mu' \in A$, $x, x' \in \omega_0(M)$, and $y, y' \in \omega_1(M)^\vee$,
    \begin{itemize}
      \item $(M, \lambda x + \lambda'x', y) -\lambda(M, x, y) - \lambda'(M, x', y)$;
      \item $(M, x, \mu y + \mu'y') - \mu(M, x, y) - \mu'(M, x, y')$.
    \end{itemize}
    \item For a morphism $\phi \colon M \lra M'$ in $\cat{T}$, $x \in \omega_0(M)$, and $y' \in \omega_1(M')^\vee$,
    \begin{itemize}
      \item $(M, x, \omega_1(\phi)^\vee(y')) - (M', \omega_0(\phi)(x), y')$. 
    \end{itemize}
  \end{enumerate}
  The quotient $T/R$ is denoted by $\peralg_\cat{T}(\omega_0, \omega_1)$, and we write $[M, x, y]$ for the residue class represented by a triple $(M, x, y)$. For two triples $(M, x, y)$ and $(M', x', y')$, one checks that
  \begin{align}
    [M, x, y] + [M' ,x',y'] = [M\oplus M', (x,x'), (y,y')]. \label{eq:TripleSum}
  \end{align}
  Thus, any element of $\peralg_{\cat{T}}(\omega_0, \omega_1)$ can be represented by a single triple.

  Taking tensor products entry by entry in two triples gives $\peralg_\cat{T}(\omega_0, \omega_1)$ a ring structure with unit $[\tuni, 1, 1^\vee]$. We can show that $\Isomts_{\cat{T}}(\omega_0, \omega_1)$ is isomorphic to $\Spec \peralg_{\cat{T}}(\omega_0, \omega_1)$ \cite[\S 2.3]{brownnotes}. 

  Suppose that we are given a trivialization $\alpha \in \Isomts_{\cat{T}}(\omega_0, \omega_1)(B)$ of the isomorphism torsor over a nonzero $A$-algebra $B$. The corresponding map of $A$-algebras
  \[\int_\alpha \colon \peralg_{\cat{T}}(\omega_0, \omega_1) \lra B\] 
  sends the class $[M,x,y]$ to the image of $x\otimes 1 \in \omega_0(M)\tensor_A B$ under the composite
  \begin{align*}
    \omega_0(M)\tensor_A B \overset{\alpha}{\cong} \omega_1(M)\tensor_A B \xrightarrow{y\otimes\id_B} B.
  \end{align*}
\end{numpar}

\begin{numpar}\label{par:ProalgebraicCompletionModoki}
  Let $G$ be a group, and let $\Rep_k(G)$ be the category of finite-dimensional representations of $G$ over $k$. Take a full Tannakian subcategory $\cat{T}$ of $\Rep_k(G)$. Then the forgetful functor determines a fiber functor of $\cat{T}$
  \[\omega^\fgt \colon \cat{T} \lra \vect_k,\]
  and we let $\mathbf{G}$ denote its Tannakian fundamental group. Each element of $G$ determines a monoidal automorphism of the forgetful fiber functor through its action on representations. Hence, this gives a canonical group homomorphism $\Psi \colon G \lra \mathbf{G}(k)$.
\end{numpar}

\begin{lemma}\label{lem:ProalgebraicCompletionDense}
  Suppose that $\cat{T}$ is stable under forming subobjects, that is, if $V$ is an object of $\cat{T}$ and $W\subseteq V$ is a subrepresentation, then $W$ also belongs to $\cat{T}$. Then, the image of the morphism $\Psi \colon G \lra \mathbf{G}(k)$ is Zariski dense.
\end{lemma}
\begin{proof}
  Let $A$ denote the coordinate ring of $\mathbf{G}$. As we saw in \cref{par:IsomTorsorCoordinateRing}, each element of $A$ is represented by a triple $[V,x,y]$, where $V$ is an object of $\cat{T}$, $x \in V$, and $y \in V^\vee$.

  For each $\sigma \in G$, let $\phi_\sigma \colon A \lra k$ denote the morphism corresponding to the $k$-rational point $\Psi(\sigma) \in \mathbf{G}(k)$, and write $\mathfrak{p}_\sigma \subseteq A$ for its kernel. From the description in \cref{par:IsomTorsorCoordinateRing}, this morphism is given by
  $\phi_\sigma ([V,x,y]) = y(\sigma (x))$.
  To prove the desired density, it suffices to show $\displaystyle \bigcap_{\sigma \in G} \mathfrak{p}_\sigma = 0$.  
  Suppose that $[V,x,y]$ belongs to the kernel of $\phi_\sigma$ for every $\sigma \in G$, that is, $y(\sigma(x))=0$. Let $W$ be the $k$-vector subspace of $V$ spanned by the set $\{\sigma(x) \mid \sigma \in G\}$. Since $W$ is a subrepresentation of $V$, it belongs to $\cat{T}$, and we have
  \[[V, x, y] = [W, x, y|_W] = [W, x, 0] = 0.\]
  Thus, we have $\displaystyle \bigcap_{\sigma \in G} \mathfrak{p}_\sigma =0$.
\end{proof}

\begin{numpar}\label{par:ScalarExtensionTannakianCategories}
  Let us briefly review scalar extension of Tannakian categories. Since all Tannakian categories we encounter in this paper are neutral, we restrict ourselves to the neutral case. See \cite[III.9]{milnetannaka} and \cite{stalder2008scalar} for details.

  For a Tannakian category $\cat{T}$ over $k$ and a field extension $k'/k$, we write $\cat{T}_{k'}$ for the scalar extension of $\cat{T}$ to $k'$ (see \cite[III.9]{milnetannaka} or \cite[1.3]{stalder2008scalar} for the definition). We have a canonical exact $k$-linear symmetric monoidal functor
 \[t \colon \cat{T} \lra \cat{T}_{k'};\quad V \longmapsto V\tensor_k k'.\]
\end{numpar}

\begin{lemma}\label{lemma:ScalarExtensionProperties}
  Let $\cat{T}$ be a neutral Tannakian category over $k$.
  \begin{enumerate}
    \item For all $X$, $Y \in \cat{T}$, the induced morphisms
    \begin{align*}
      &\Hom_{\cat{T}}(X, Y) \tensor_k k' \lra \Hom_{\cat{T}_{k'}}(t(X), t(Y)),\\
      &\Ext^1_{\cat{T}}(X, Y) \tensor_k k' \lra \Ext^1_{\cat{T}_{k'}}(t(X), t(Y))
    \end{align*}
    are isomorphisms.

    \item Let $\cat{T}'$ be a $k'$-linear Tannakian category, and let $F \colon \cat{T} \lra \cat{T}'$ be a right exact $k$-linear symmetric monoidal functor. Then, there exists a right exact $k'$-linear symmetric monoidal functor $\widetilde{F} \colon \cat{T}_{k'} \lra \cat{T}'$ and a symmetric monoidal natural isomorphism $\alpha \colon F \lra \widetilde{F} \circ t$, and such a pair $(\widetilde{{F}}, \alpha)$ is unique up to unique isomorphism.
    
    %\item Let $\omega \colon \cat{T} \lra \vect_{k'}$ be a fiber functor over a field extension $k'/k$. Then, it extends to a fiber functor $\omega_{k'} \colon \cat{T}_{k'} \lra \vect_{k'}$, and $\cat{T}_{k'}$ is a neutral Tannakian category with respect to $\omega_{k'}$.
  \end{enumerate}
\end{lemma}
\begin{proof}
  For the first assertion, we may identify $\cat{T}$ with the category $\Rep_k(G)$ of an affine group scheme $G$ over $k$. Then, $\cat{T}_{k'}$ is identified with $\Rep_{k'}(G\tensor_{k}k')$ \cite[Theorem 3.1.7]{stalder2008scalar}. The Hom group and the first extension groups of $\Rep_k(G)$ are identified with its rational cohomology groups \cite[I.4.2, I.4.4]{jantzen}: $\Ext^i_{\Rep_k(G)}(X,Y) \cong \homol^i(G, X^\vee\tensor_{k} Y)$ for $i=0,1$.
  Therefore, the assertion follows from the flat base change theorem for the rational cohomology of group schemes \cite[Proposition I.4.13]{jantzen}.

  For the second assertion, see \cite[Theorem 1.4.1, Proposition 2.1.5, and Remark 2.1.6]{stalder2008scalar}.
\end{proof}

\subsection{Mixed Tate categories}\label{subsec:GeneralitiesMTCat}
We continue to let $k$ be a field of characteristic zero. We shall review some basic properties of mixed Tate categories. For general background, see \cite[\S 2.1]{bdpoly} and \cite[\S 2.1]{delgon}. 

\begin{definition}\label{def:MTCat}
  A \emph{mixed Tate category} over $k$ is a pair $(\cat{T}, k(1))$ consisting of a Tannakian category $\cat{T}$ over $k$ and a distinguished tensor-invertible object $k(1)$ satisfying the following axioms:
  \begin{enumerate}
    \item The objects $k(i):= k(1)^{\otimes i}$, for $i\in\Z$, are pairwise non-isomorphic;
    \item every simple object of $\cat{T}$ is isomorphic to some $k(i)$;
    \item $\Ext^1_{\cat{T}}(k(0), k(i)) = 0$ for $i \leq 0$.
  \end{enumerate}
  The object $k(1)$ is called the \emph{Tate object}.

  A functor $F \colon \cat{T} \lra \cat{T}'$ between two mixed Tate categories is said to be a \emph{mixed Tate functor} if $F$ is a functor of Tannakian categories and $F(k(1)) \cong k(1)$.
\end{definition}

\begin{numpar}\label{par:MTWeightFiltration}
  Every object $M$ in a mixed Tate category $\cat{T}$ admits a canonical increasing filtration called the \emph{weight filtration} $W_\bullet M$, which has the following properties.
  \begin{enumerate}
    \item $W_\bullet$ is finite, exhaustive, and separated;
    \item $W_\bullet$ is compatible with tensor products in the sense that we have
    \[\gr^W_{2n}(M \otimes N) \cong \bigoplus_{p+q=n}\gr^W_{2p}M \otimes \gr^W_{2q}N\]
    for $M ,N \in \cat{T}$;
    \item $W_{2n}M =W_{2n+1}M$ for each $n$;
    \item each graded piece $\gr^W_{2n}M := W_{2n}M/W_{2n-1}M$ is isomorphic to a finite direct sum of copies of $k(-n)$.
  \end{enumerate}
  To prove the existence of such filtrations, one can use a Jordan--Hölder filtration essentially in the same way as in the proof of \cite[Théorème 5.3.5]{bbdg}. Every morphism in $\cat{T}$ is strict with respect to these filtrations, that is, for a morphism $f \colon M \lra M'$ in $\cat{T}$, $f(W_{2n}M) = W_{2n}M' \cap f(M)$ holds for each $n$.

  For an object $M$ in $\cat{T}$ and $n \in \Z$, we set
  \[\omega^\can_n(M) := \Hom_{\cat{T}}(k(-n), \gr^W_{2n}M).\]
  This determines a functor $\omega_n^\can \colon \cat{T} \lra \vect_k$. Taking the direct sum of these functors gives a functor to the category of graded $k$-vector spaces
  \[\omega^\can_\bullet := \bigoplus_{n \in \Z} \omega^\can_n \colon \cat{T} \lra \grvect_k.\]
  Forgetting the grading, we obtain a fiber functor $\omega^\can$, which we call the \emph{canonical fiber functor}. Every mixed Tate category is thus neutral and equivalent to the category of finite-dimensional representations of $\Autts(\omega^\can)$. The weight filtration on $\omega^\can(X)$ is given by
  \[W_{2n}(\omega^\can(X)) = \bigoplus_{k \leq n} \omega^\can_k(X).\]
\end{numpar}

\begin{remark}\label{rem:SignConventionTateTwist}
  Our grading convention for the canonical fiber functor is the one used in \cite{brown2012mixed} and \cite{bgf}. Some authors, however, define the degree-$n$ part of the canonical fiber functor to be
  \[\omega^\can_n(M) := \Hom_{\cat{T}}(k(n), \gr^W_{-2n}M).\]
  This opposite grading is used in \cite{bdpoly} and \cite{delgon}, for example.
\end{remark}

\begin{lemma}\label{lemma:MTCatIsomTorsorGeomInteg}
  Let $\cat{T}$ be a mixed Tate category over $k$, and $\omega, \omega' \colon \cat{T} \lra \vect_k$ be two fiber functors. Then, the isomorphism torsor $\Isomts_{\cat{T}}(\omega, \omega')$ is geometrically integral.
\end{lemma}
\begin{proof}
  The Tannakian fundamental group of a mixed Tate category with respect to the canonical fiber functor is canonically decomposed into a semidirect product of $\Gm$ and a prounipotent group \cite[\S 2.1]{bdpoly}. Since every unipotent group over a field of characteristic zero is smooth and geometrically connected (see \cite[Summary 1.36, Theorem 3.23]{milne2017algebraic} and \cite[\S 8.5 Corollary]{waterhouse}), we obtain the conclusion.
\end{proof}

Given a mixed Tate functor, whether it is fully faithful or is an equivalence can be detected by the morphism induced on extension groups under certain conditions.

\begin{proposition}\label{prop:MTCatEquivalenctCriterion}
  Let $\cat{T}_0$ and $\cat{T}_1$ be mixed Tate categories, and $F \colon \cat{T}_0 \lra \cat{T}_1$ be a mixed Tate functor. Assume that $\Ext^1_{\cat{T}_i}(k(0), k(n))$ is finite-dimensional for each $n \in \Z$ and $i=0,1$. 
  \begin{enumerate}
    \item Then, the following conditions are equivalent.
    \begin{enumerate}
      \item The morphism
      \[\Ext^1_{\cat{T}_0}(k(0), k(n)) \lra \Ext^1_{\cat{T}_1}(k(0), k(n))\]
      induced by $F$ is injective for every $n\in\Z$.
      \item For every pair of fiber functors $\omega_i \colon \cat{T}_i \lra \vect_k$ $(i=0,1)$ satisfying $\omega_0 \cong \omega_1 \circ F$ as tensor functors, the morphism
      \[\Autts_{\cat{T}_1}(\omega_1) \lra \Autts_{\cat{T}_0}(\omega_0)\]
      of affine group schemes induced by $F$ is faithfully flat.
      \item $F$ is fully faithful.
    \end{enumerate}

    \item Assume furthermore that we have
      \[\Ext^2_{\cat{T}_0}(k(0), k(n)) =\Ext^2_{\cat{T}_1}(k(0), k(n)) =0\]
    for every $n\in\Z$. Then, the following conditions are equivalent.
    \begin{enumerate}
      \item The morphism
      \[\Ext^1_{\cat{T}_0}(k(0), k(n)) \lra \Ext^1_{\cat{T}_1}(k(0), k(n))\]
      induced by $F$ is bijective for every $n\in\Z$.
      \item For every pair of fiber functors $\omega_i \colon \cat{T}_i \lra \vect_k$ $(i=0,1)$ satisfying $\omega_0 \cong \omega_1 \circ F$ as tensor functors, the morphism
      \[\Autts_{\cat{T}_1}(\omega_1) \lra \Autts_{\cat{T}_0}(\omega_0)\]
      of affine group schemes induced by $F$ is an isomorphism.
      \item $F$ is an equivalence of categories.
    \end{enumerate}
  \end{enumerate}
\end{proposition}
\begin{proof}
  For $i=0,1$, set $G_i = \Autts_{\cat{T}_i}(\omega_i^\can)$ and let $U_i$ be its prounipotent radical. We write $\lie{u}_i$ for the Lie algebra of $U_i$. As described in \cite[\S 2.1]{bdpoly}, each $\lie{u}_i$ is a complete, strictly negatively graded Lie algebra: it is the completion, with respect to degree, of a graded Lie algebra concentrated in strictly negative degrees\footnote{As mentioned in \cref{rem:SignConventionTateTwist}, \cite{bdpoly} employs the opposite grading convention for the canonical fiber functor, so the cited work proves the Lie algebra to be strictly \emph{positively} graded.}. By \cite[Proposition A.15]{delgon}, under the assumption that every $\Ext^1_{\cat{T}_i}(k(0), k(n))$ is finite-dimensional, we have equivalences of categories
  \begin{align*}
    \cat{T}_i \simeq \grRep_k(\lie{u}_i),
  \end{align*}
  where $\grRep_k(\lie{u}_i)$ is the category of finite-dimensional graded continuous representations of the graded Lie algebra $\lie{u}_i$. Moreover, the degree $-n$ part of the abelianization $\lie{u}_i^\ab = \lie{u}_i/\overline{[\lie{u}_i, \lie{u}_i]}$ is identified with the dual of the first extension group:
  \[(\lie{u}_i)_{-n}^\ab \cong \Ext^1_{\cat{T}_i}(k(0), k(n))^\vee.\]
  
  Let us prove (1). Condition (a) implies that the morphism $\lie{u}_1^\ab \lra\lie{u}_0^\ab$ is a surjection. \cite[Proposition 2.1]{hainmatweighted} shows that if a morphism of strictly negatively graded Lie algebras induces a surjection on abelianizations, the original morphism is also surjective, so in the present case, $\lie{u}_1 \lra \lie{u}_0$ is surjective. Thus $U_1 \lra U_0$ is faithfully flat, and so is $G_1 \lra G_0$ by virtue of the canonical semidirect decomposition. This proves (b) for the canonical fiber functor. In the general case, take an isomorphism between the given fiber functor and the canonical one over some field extension of $k$, and use the fact that faithful flatness descends along faithfully flat morphisms.

  Since a faithfully flat morphism of affine group schemes induces a fully faithful functor on their representation categories \cite[Proposition 2.21 (a)]{delmil}, (b) implies (c).

  Assume (c). If an extension class $E \in \Ext^1_{\cat{T}_0}(k(0), k(n))$ is mapped to zero by $F$, then the fullness of $F$ allows us to lift the splitting $k(0) \lra F(E)$ to a morphism $k(0) \lra E$ in $\cat{T}_0$, and the faithfulness implies that the lift splits $E$. Therefore $F$ induces an injection on the required extension groups.

  We now prove (2). By \cite[A.366--368]{bgf}, the vanishing of second extension groups implies that $\lie{u}_i$ is the completion of a free Lie algebra. Thus, if the morphism $\lie{u}_1 \lra \lie{u}_0$ becomes an isomorphism after abelianization, then it is already an isomorphism. This proves $\text{(a)} \implies \text{(b)}$. The remaining implications are immediate.
\end{proof}

\subsection{Galois representations}\label{subsec:GalRep}
Here we recall some notions concerning $p$-adic Galois representations. By a $p$-adic representation we mean a finite-dimensional continuous $\Q_p$-representation. For a topological group $G$, we write $\Rep_{\Q_p}(G)$ for the category of $p$-adic representations of $G$.

For a finite set of primes $S$, we write $\Q_S$ for the maximal subextension of $\overline{\Q}/\Q$ unramified outside $S$, and we put $G_{\Z[S^{-1}]} = \Gal(\Q_S/\Q)$. If $S$ contains $p$, a $p$-adic representation of $G_{\Z[S^{-1}]}$ is equivalent to a $p$-adic representation of $G_{\Q}$ unramified outside $S$.

\begin{numpar}\label{par:FontainePeriod}
  We recall Fontaine's $p$-adic period rings. See \cite{bergerintro,bricon} for details. We fix an algebraic closure $\overline{\Q_p}$ of $\Q_p$ and its completion $\C_p$. For a ring $R$ of characteristic $p$, we write $W(R)$ for the ring of Witt vectors and $[x] \in W(R)$ for the Teichmüller lift of $x \in R$.
  
  Let $\Etil^+$ be the set
  \[\Etil^+ = \lim_{x \mapsto x^p} \integ_{\C_p} = \left\{(x^{(0)}, x^{(1)},\dots)\ \middle|\ (x^{(i+1)})^p = x^{(i)}\right\}.\]
  Define the sum and the product of two elements $x = (x^{(i)})$ and $y=(y^{(i)})$ of $\Etil^+$ by
  \[(x + y)^{(i)} = \lim_{j\to\infty} \left(x^{(i+j)} + y^{(i+j)}\right)^{p^j},\quad (xy)^{(i)} = x^{(i)}y^{(i)}.\]
  These operations make $\Etil^+$ into a perfect local ring of characteristic $p$. Choose compatible systems $p^\flat = (p, p^{1/p}, p^{1/p^2},\dots)$ and $\epsilon = (1, \zeta_{p}, \zeta_{p^2},\dots)$ in $\Etil^+$ with $\zeta_{p^n}$ primitive, and put $\epsilon_1 = (\zeta_{p}, \zeta_{p^2},\dots)$. There exists a canonical surjection of rings
  \[\theta \colon W(\Etil^+)[1/p] \lra \C_p; \quad \sum_{n\gg -\infty} p^n[x_n] \longmapsto \sum_{n\gg -\infty} p^n x_n^{(0)},\]
  and its kernel is generated by $\xi = [p^\flat]-p$ or equivalently by $\displaystyle \omega =  \frac{[\epsilon]-1}{[\epsilon_1]-1}$. Define
  \[\Bdr^+ = \lim_{n} {W(\Etil^+)[1/p]/(\xi^n)},\quad \Bcr^+ = \left({W(\Etil^+)\left[\frac{\xi^n}{n!}\ \middle|\ n \geq 0\right]}^\wedge\right)[1/p],\]
  where $(-)^\wedge$ denotes the $p$-adic completion.
  Put $t = \log [\epsilon] \in \Bcr^+$, and set $\B_\placeholder = \B_\placeholder^+[1/t]$ for $\placeholder \in \{\dR, \cris\}$. $\Bdr^+$ is a complete discrete valuation ring with uniformizer $t$, and thus $\Bdr$ is its fraction field. The ring $\Bdr$ is endowed with a $G_{\Q_p}$-action, and $\Bcr$ can be regarded as a $G_{\Q_p}$-stable subalgebra of $\Bdr$. Moreover, $\Bcr^+$ and $\Bcr$ are equipped with a Frobenius endomorphism $\phi$. We have
  \[\sigma(t) = \chi_p(\sigma)t \quad (\sigma \in G_{\Q_p}),\quad \phi(t)=pt,\]
  where $\chi_p$ denotes the $p$-adic cyclotomic character.
  The ring $\Bdr$ is equipped with a decreasing filtration $\Fil^\bullet \Bdr$ defined by $\Fil^i\Bdr = t^i\Bdr^+$.
\end{numpar}

\begin{lemma}\label{lem:BcrisProperties}
  \begin{enumerate}
    \item The Frobenius endomorphism $\phi$ is injective.
    \item Let $\Bcr'$ be the set
    \[\{x \in \Bcr \mid \phi^n(x) \in \Bcr \cap \Bdr^+ \text{ for all $n\geq 0$}\}.\]
    Then one has $\phi(\Bcr') \subseteq \Bcr^+$ if $p\neq 2$, and $\phi^2(\Bcr') \subseteq \Bcr^+$ if $p= 2$.
  \end{enumerate}
\end{lemma}
\begin{proof}
  See \cite[Theorem 9.1.8]{bricon} for (1), and \cite[Théorème 5.3.7]{fontaine1994corps} for (2).
\end{proof}

\begin{numpar}\label{par:BreveQpQuotient}
  Let us introduce a quotient of $\Bcr^+$, whose projection is Galois- and Frobenius-equivariant \cite[5.3.3]{fontaine1994corps}. We have a canonical projection
  \[\Etil^+ = \lim_{x\mapsto x^p} \integ_{\C_p} \lra \integ_{\C_p}/\mathfrak{m}_{\C_p} \cong \overline{\F_p};\quad (x^{(i)}) \longmapsto x^{(0)}\ \mathrm{mod}\ \mathfrak{m}_{\C_p}.\]
  Taking the ring of Witt vectors, we obtain a morphism $\nu' \colon W(\Etil^+) \lra W(\overline{\F_p})$.
  The codomain is isomorphic to the ring of integers of $\widehat{\Q_p^\mathrm{ur}} \subseteq \C_p$, the completion of the maximal unramified extension of $\Q_p$. One can show that this map naturally extends to
  \[\nu \colon \Bcr^+ =  \left(W(\Etil^+)\left[\frac{\xi^n}{n!} \ \middle|\ n \geq0\right]^\wedge\right)[1/p] \lra W(\overline{\F_p})[1/p] =: \breve{\Q}_p.\]
  By construction, $\nu$ is surjective and commutes with the Galois action and the Frobenius endomorphism. Since the image of $[\epsilon]$ under $\nu$ is 1, $t$ belongs to the kernel of $\nu$.
\end{numpar}

\begin{definition}\label{def:FontaineFunctor}
  For $\placeholder \in \{\dR, \cris\}$ and a $p$-adic representation $V$ of $G_{\Q_p}$, we define
  \[\dieu_\placeholder (V) = (\B_\placeholder \tensor_{\Q_p} V)^{G_{\Q_p}},\]
  where $\B_\placeholder \tensor_{\Q_p} V$ is equipped with the diagonal action. Multiplication gives the equivariant map
  \[\alpha^V_\placeholder \colon \B_\placeholder \tensor_{\Q_p} \dieu_\placeholder(V) \hookrightarrow \B_\placeholder \tensor_{\Q_p} (\B_\placeholder \tensor_{\Q_p} V) \xrightarrow{\text{multiplication}} \B_\placeholder \tensor_{\Q_p} V.\]
  We call its entries in $\Q_p$-bases \emph{periods} of $V$. We say that $V$ is \emph{de Rham} or \emph{crystalline} when the corresponding morphism is an isomorphism. For a $p$-adic representation $V$ of $G_{\Z[S^{-1}]}$ with $p \in S$, we say that $V$ is \emph{de Rham} or \emph{crystalline} if its restriction to $G_{\Q_p}$ is de Rham or crystalline, respectively. 

  For $G = G_{\Q_p}$ or $G_{\Z[S^{-1}]}$, the corresponding full subcategory of $\Rep_{\Q_p}(G)$ consisting of de Rham or crystalline representations is denoted by $\Rep^\dR_{\Q_p}(G)$ or $\Rep^\cris_{\Q_p}(G)$, respectively.
\end{definition}

\begin{lemma}\label{lem:MixedTateCrystallineRepBcrisplus}
  Let $V$ be a crystalline representation of $G_{\Q_p}$ formed as an iterated extension of $\Q_p(n)$ for $n \leq 0$. Then, the periods of $V$ belong to $\Bcr^+$.
\end{lemma}
\begin{proof}
  Let $P$ be the $\Q_p$-vector subspace of $\Bcr$ spanned by crystalline periods of $V$. This is finite-dimensional because $V$ is. Since the Hodge--Tate weights of $V$ are nonnegative integers, we have
  \[\dieu_\dR (V) = \Fil^0(\dieu_\dR(V)) = (\Bdr^+ \tensor_{\Q_p} V)^{G_{\Q_p}}.\]
  Thus, $P \subseteq \Bcr \cap \Bdr^+$. Since $P$ is Frobenius-stable and $\phi$ is injective (\cref{lem:BcrisProperties}), the finite-dimensionality of $P$ forces $\phi|_P$ to be an automorphism of $P$. Thus, $P$ is contained in $\Bcr'$ of \cref{lem:BcrisProperties}, so $P = \phi^2(P) \subseteq \Bcr^+$.
\end{proof}

\subsection{Specific mixed Tate categories}\label{subsec:SpecificMTCat}
We introduce three mixed Tate categories: the category of mixed Tate global crystalline Galois representations $\mtRep_{\Q_p}^\cris(G_{\Z[S^{-1}]})$, its local version $\mtRep_{\Q_p}^\cris(G_{\Q_p})$, and the category of mixed Tate motives $\MT(\Z[S^{-1}])$. We review their extension groups and introduce functors connecting them.

\begin{numpar}\label{par:MTRepCrisGlobal}
  Let $S$ be a finite set of primes containing $p$. We define the category $\mtRep_{\Q_p}^\cris(G_{\Z[S^{-1}]})$ to be the smallest rigid symmetric monoidal full subcategory of $\Rep_{\Q_p}^{\cris}(G_{\Z[S^{-1}]})$ containing $\Q_p(1)$ and closed under extensions. The extension groups of this category are as follows (see \cite[Theorem 9.2, Proposition 9.6]{hainmatweighted}\footnote{The category $\mtRep_{\Q_p}^\cris(G_{\Z[S^{-1}]})$ is the same as the category $\mathcal{M}TM_\ell(\integ_{\Q,S\setminus[\ell]})$ in their notation, with $\ell=p$.} for details):
  \begin{align}
    &\Ext^i_{\mtRep_{\Q_p}^\cris(G_{\Z[S^{-1}]})}(\Q_p(0), \Q_p(n)) \nonumber\\
    &\qquad \cong \begin{cases}
      \Q_p & (i=n=0),\\
      \homol^1_{ \bkf}(G_{\Z[S^{-1}]}, \Q_p(n)) & (\text{$i=1$ and $n>0$}),\\
      0 & (\text{otherwise}),
    \end{cases}
    \label{eq:mtcglExt}
  \end{align}
  where the subscript ``f'' indicates the crystalline local condition in the sense of \cite[3.7.2]{blochkato}, that is, for a $p$-adic representation $V$ of $G_{\Q_p}$, we set
  \[\homol^1_{ \bkf}(G_{\Q_p}, V) := \Ker(\homol^1(G_{\Q_p}, V) \lra \homol^1(G_{\Q_p}, \Bcr\tensor_{\Q_p}V)),\]
  and for a $p$-adic representation $V$ of $G_{\Z[S^{-1}]}$, we define $\homol^1_{ \bkf}(G_{\Z[S^{-1}]}, V)$ by the pullback diagram below:
  % https://q.uiver.app/#q=WzAsNCxbMCwxLCJcXGhvbW9sX3tcXGN0cyxcXGJrZn0oR197Rl97XFxwbGFjZXtwfX19LCBWKSJdLFsxLDEsIlxcaG9tb2xfe1xcY3RzfShHX3tGX3tcXHBsYWNle3B9fX0sIFYpIl0sWzEsMCwiXFxob21vbF97XFxjdHN9KEdfe1xcaW50ZWdfe0YsU319LCBWKSJdLFswLDAsIlxcaG9tb2xfe1xcY3RzLFxcYmtmfShHX3tcXGludGVnX3tGLFN9fSwgVikiXSxbMiwxLCJcXGxvY197XFxwbGFjZXtwfX0iXSxbMCwxLCIiLDIseyJzdHlsZSI6eyJ0YWlsIjp7Im5hbWUiOiJob29rIiwic2lkZSI6InRvcCJ9fX1dLFszLDBdLFszLDJdLFszLDUsIiIsMSx7ImxldmVsIjoxLCJzdHlsZSI6eyJuYW1lIjoiY29ybmVyIn19XV0=
  \[\begin{tikzcd}[ampersand replacement=\&]
    {\homol^1_{\bkf}(G_{\Z[S^{-1}]}, V)} \& {\homol^1(G_{\Z[S^{-1}]}, V)} \\
    {\homol^1_{\bkf}(G_{\Q_p}, V)} \& {\homol^1(G_{\Q_p}, V)}.
    \arrow[from=1-1, to=1-2]
    \arrow[from=1-1, to=2-1]
    \arrow["{\text{localization}}", from=1-2, to=2-2]
    \arrow[""{name=0, anchor=center, inner sep=0}, hook, from=2-1, to=2-2]
    \arrow["\lrcorner"{anchor=center, pos=0.125}, draw=none, from=1-1, to=0]
  \end{tikzcd}\]
  Hence, this category is a mixed Tate category. We call an object of $\mtRep_{\Q_p}^\cris(G_{\Z[S^{-1}]})$ a \emph{mixed Tate crystalline representation of $G_{\Z[S^{-1}]}$}. We write $\mtgcris_{\Z[S^{-1}]}$ for the Tannakian fundamental group with respect to the \emph{forgetful} fiber functor. It is an affine group scheme over $\Q_p$.
\end{numpar}

\begin{numpar}\label{par:MTRepLocal}
  We define the local version of the mixed Tate category of crystalline Galois representations. Let $\mtRep^\cris_{\Q_p}(G_{\Q_p})$ be the full subcategory of $\Rep^\cris_{\Q_p}(G_{\Q_p})$ consisting of representations $V$ which admit an increasing, exhaustive, and separated filtration $W_\bullet V$ by subobjects of $V$ such that $W_{2n}V= W_{2n+1}V$ holds and $W_{2n}V/W_{2n-1}V$ is a finite direct sum of copies of $\Q_{p}(-n)$ for all $n\in\Z$. We can show that such a filtration is unique if it exists, and every extension of $\Q_p(0)$ by itself splits in this subcategory. Chatzistamatiou and Ünver showed that this category is Tannakian \cite[Lemma 1.1.10, Proposition 1.3.8]{chaunv}.

  The first extension groups are computed as follows:
  \begin{align}
    &\Ext^1_{\mtRep_{\Q_p}^\cris(G_{\Q_p})}(\Q_p(0), \Q_p(n)) 
    \cong \begin{cases}
      \homol^1_{ \bkf}(G_{\Q_p}, \Q_p(n)) & (n>0),\\
      0 & (n\leq 0).
    \end{cases}\label{eq:mtclocExt}
  \end{align}
  The group $\homol^1_{ \bkf}(G_{\Q_p}, \Q_p(n))$ is a one-dimensional $\Q_p$-vector space for all $n>0$ \cite[Example 3.9]{blochkato}. The computation above shows that $\mtRep_{\Q_p}^\cris(G_{\Q_p})$ is a mixed Tate category. The extension groups in degrees greater than one also vanish. Their vanishing requires an additional argument, which we omit because it is not needed here.

  We call an object of $\mtRep_{\Q_p}^\cris(G_{\Q_p})$ a \emph{mixed Tate crystalline representation of $G_{\Q_p}$}. We write $\mtgcris_{\Q_p}$ for the Tannakian fundamental group with respect to the \emph{forgetful} fiber functor. It is an affine group scheme over $\Q_p$.
\end{numpar}

\begin{lemma}\label{lem:GlobalCompletionZariskiDensity}
  The canonical group homomorphisms
  \begin{align*}
    &\Psi_{\Z[S^{-1}]} \colon G_{\Z[S^{-1}]} \lra \mtgcris_{\Z[S^{-1}]}(\Q_p),\quad
    \Psi_{\Q_p} \colon G_{\Q_p} \lra \mtgcris_{\Q_p}(\Q_p)
  \end{align*}
  constructed as in \cref{par:ProalgebraicCompletionModoki} have Zariski-dense images.
\end{lemma}
\begin{proof}
  Let $G$ be $G_{\Q_p}$ or $G_{\Z[S^{-1}]}$. By virtue of \cref{lem:ProalgebraicCompletionDense}, it suffices to prove the stability of $\mtRep_{\Q_p}^{\cris}(G)$ under forming subobjects in the category of $p$-adic representations. Let $M$ be an object of $\mtRep_{\Q_p}^{\cris}(G)$, and let $N$ be a subrepresentation of $M$. Since crystalline representations are stable under forming subobjects, $N$ is also crystalline. We can define a filtration on $N$ using the weight filtration of $M$ by $W_{i}N := W_i M \cap N$.
  One can check that this determines a weight filtration on $N$. Hence, $N$ is a mixed Tate representation in both cases.
\end{proof}

\begin{numpar}\label{par:MTMNumberField}
  We introduce the category of mixed Tate motives. Let $S$ be a finite set of primes. The category of \emph{mixed Tate motives over $\Z[S^{-1}]$} can be defined as in \cite[\S 1.7]{delgon}. This is a mixed Tate category, and its extension groups are computed as follows \cite[2.1.3]{delgon}:
  \begin{align}
    \Ext^i_{\MT(\Z[S^{-1}])}(\Q(0), \Q(n)) \cong
    \begin{cases}
      \Q & (i=n=0),\\
      K_{2n-1}(\Z[S^{-1}])_\Q & (\text{$i=1$ and $n\geq 1$}),\\
      0 & (\text{otherwise}).
    \end{cases}\label{eq:ExtMTNumberField}
  \end{align}
  For the $K$-groups of $\Z[S^{-1}]$, we have the following isomorphisms \cite[Theorem V.6.8]{weibelkbook}:
  \begin{align}
    K_{2n-1}(\Z[S^{-1}])_\Q \cong
    \begin{cases}
      \Z[S^{-1}]^\times\tensor_{\Z}\Q & (n=1),\\
      K_{2n-1}(\Q)_\Q & (n\geq 2).
    \end{cases}
  \end{align}
  This gives the following dimensions.
  \begin{align}
    &\dim_{\Q}(\Ext^1_{\MT(\Z[S^{-1}])}(\Q(0),\Q(n)))
    =\begin{cases}
      |S| & (n=1),\\
      1 & (\text{$n>1$ and $n$ is odd}),\\
      0 &(\text{otherwise}).
    \end{cases}\label{eq:RankKGroupSInteger}
  \end{align}
\end{numpar}

\begin{numpar}\label{par:RealizationsMTNumberField}
  The de Rham realization $\realdr$ and Betti realization $\realb$ on $\MT(\Z[S^{-1}])$ take values in $\Vect_{\Q}$. The de Rham realization is canonically isomorphic to the canonical fiber functor $\omega^\can$, and is equipped with two filtrations, namely the weight filtration $W_{\bullet}$ (\cref{par:MTWeightFiltration}) and the Hodge filtration $\displaystyle F^p \realdr(M) = \bigoplus_{k \geq p} \omega^\can_k(M)$  \cite[\S 2.9, Proposition 2.10]{delgon}.

  The $\ell$-adic étale realization $\realltil$ takes values in $\Rep_{\Q_\ell}(G_{\Q})$ \cite[Chapter 9]{huberreal}, \cite[\S 1.5]{delgon}. We write $\reall$ for the fiber functor with values in $\Vect_{\Q_\ell}$ obtained by forgetting the $G_\Q$-action on $\realltil$. A field subscript denotes extension of scalars as in \cref{par:ScalarExtensionTannakianCategories}. If $p \notin S$, the $p$-adic étale realization is unramified outside $S\cup \{p\}$ \cite[Proposition 1.8]{delgon} and crystalline at $p$ \cite[Theorem 2.2.3]{chaunv}, so it induces a functor
  \[\realptil_{\Q_p} \colon \MT(\Z[S^{-1}])_{\Q_p} \lra \mtRep^\cris_{\Q_p}(G_{\Z[(S\cup\{p\})^{-1}]}).\]
\end{numpar}

\begin{numpar}\label{par:ComparisonMTNumberField}
  Fixing embeddings $\overline{\Q}\lra \C$ and $\overline{\Q} \lra \overline{\Q_p}$, we have the following comparison isomorphisms.
  \begin{align*}
    &\compd{\bti} \colon \realdr \tensor_{\Q} \C \cong \realb \tensor_{\Q} \C,\\
    &\compd{p} \colon \realdr_{\Q_p}\tensor_{\Q_p} \Bdr \cong \realp_{\Q_p} \tensor_{\Q_p} \Bdr,\\
    &\mathrm{c}_{\bti,\ell} \colon \realb \tensor_{\Q} \Q_\ell \cong \reall,\quad
    \mathrm{c}_{\bti,\ell} \colon \realb_{\Q_\ell} \cong \reall_{\Q_\ell}.
  \end{align*}
  Comparison isomorphisms $\compd{\bti}$ and $\mathrm{c}_{\bti,\ell}$ are as described in \cite[\S\S 2.11, 2.15]{delgon}. Déglise and Nizioł \cite[4.15]{degniz} constructed a comparison isomorphism on Voevodsky's category:
  \[\mathbf{R}\Gamma_{\dR} \tensor_{\Q_p} \Bdr \cong \mathbf{R}\Gamma_{p\text{-ét}} \tensor_{\Q_p} \Bdr \colon \DMgm(\Q_p)_{\Q_p} \lra \mathrm{D}^{\mathrm{b}}(\Bdr).\]
  By restricting along
  \[\MT(\Q) \subseteq \DMgm(\Q)_{\Q} \lra \DMgm(\Q_p)_{\Q_p}\]
  and taking the zeroth cohomology $\homol^0 \colon \mathrm{D}^{\mathrm{b}}(\Bdr) \lra \Vect_{\Bdr}$, we obtain a natural isomorphism between $\realdr \tensor_{\Q}\Bdr$ and $\realp \tensor_{\Q_p} \Bdr$. Extending the scalars gives the isomorphism $\compd{p}$ above.

  For an object $M$ of $\MT(\Z[S^{-1}])$, taking the $G_{\Q_p}$-invariant part of the comparison isomorphism $\compd{p}$ identifies $\realdr_{\Q_p}(M)$ with $\dieu_\dR(\realptil_{\Q_p}(M))$, under which $\compd{p}$ is identified with the comparison map $\alpha^{\realptil_{\Q_p}(M)}_{\dR}$ of \cref{def:FontaineFunctor} \cite[Construction 4.6 and 4.15]{degniz}.
\end{numpar}

\begin{definition}\label{def:MotivicGaloisGroups}
  We define the \emph{$p$-adic étale (mixed Tate) motivic Galois group of $\Z[S^{-1}]$} by
  $\motgalp{\Z[S^{-1}]} := \Autts_{\MT(\Z[S^{-1}])_{\Q_p}}(\realp_{\Q_p})$.
  This is an affine group scheme over $\Q_p$.
\end{definition}

\begin{definition}\label{def:Periods}
  The comparisons determine points $\compd{\bti} \in \Isomts_{\MT(\Z)}(\realdr, \realb)(\C)$ and $\compd{p} \in \Isomts_{\MT(\Z)_{\Q_p}}(\realdr_{\Q_p}, \realp_{\Q_p})(\Bdr)$. Passing to the coordinate rings induces morphisms
  \begin{align*}
    &\int \colon \Pmot(\Z):= \peralg_{\MT(\Z)}(\realdr, \realb) \lra \C,\\
    &\int_{p} \colon \Pmotph(\Z) := \peralg_{\MT(\Z)_{\Q_p}}(\realdr_{\Q_p}, \realp_{\Q_p}) \lra \Bdr.
  \end{align*}
  We call these morphisms the \emph{realization morphisms}.
\end{definition}

\begin{numpar}\label{par:ClassicalPeriodsAndpHPeriodsMorphism}
  The Artin comparison (\cref{par:ComparisonMTNumberField}) induces an isomorphism
  \[\Isomts_{\MT(\Z)_{\Q_p}}(\realdr_{\Q_p}, \realb_{\Q_p}) \cong \Isomts_{\MT(\Z)_{\Q_p}}(\realdr_{\Q_p}, \realp_{\Q_p}).\]
  The former torsor is isomorphic to $\Isomts_{\MT(\Z)}(\realdr, \realb) \tensor_{\Q} \Q_p$ by \cite[Proposition 3.1.2]{stalder2008scalar}. Therefore, we obtain an isomorphism of $\Q_p$-algebras
  \begin{align}
    \Theta \colon \Pmot(\Z)\tensor_{\Q} \Q_p \cong \Pmotph(\Z);\quad [M,x,y] \longmapsto [M,x,y\circ \mathrm{c}_{\bti,p}^{-1}].\label{eq:ArtinComparisonPeriodAlgebra}
  \end{align}
\end{numpar}

\begin{numpar}\label{par:RelationsMTCats}
  We have a sequence of functors 
  \[\MT(\Z)_{\Q_p} \xrightarrow{\realptil_{\Q_p}} \mtRep^{\cris}_{\Q_p}(G_{\Z[1/p]}) \xrightarrow{\loc^p} \mtRep^{\cris}_{\Q_p}(G_{\Q_p}),\]
  where the second functor $\loc^p$ sends a global mixed Tate representation to its restriction along $G_{\Q_p}\subseteq G_{\Q}$. We call this functor the \emph{localization functor}.

  Taking the Tannakian fundamental groups with respect to the forgetful fiber functors and the $p$-adic étale realization functor, we obtain a sequence of morphisms of affine group schemes over $\Q_p$
  \begin{align}
    \motgalp{\Z} \xleftarrow{\realptil_{\Q_p}} \mtgcris_{\Z[1/p]} \xleftarrow{\loc^p}  \mtgcris_{\Q_p}. \label{eq:SequenceOfGroups}
  \end{align}
  For $n>0$, the morphisms induced on the first extension groups are identified with the following morphisms.
  \begin{align*}
    &\realpext{1,n} \colon K_{2n-1}(\Z)_{\Q_p} \lra \homol^1_{ \bkf}(G_{\Z[1/p]}, \Q_p(n)) \qquad \text{\eqref{eq:ExtMTNumberField}, \eqref{eq:mtcglExt}},\\
    &\loc^p_{1,n} \colon \homol^1_{ \bkf}(G_{\Z[1/p]}, \Q_p(n))\lra \homol^1_{ \bkf}(G_{\Q_p}, \Q_p(n)) \qquad \text{\eqref{eq:mtclocExt}}.
  \end{align*}
  The first morphism $\realpext{1,n}$ coincides with the $p$-adic Chern character of Gillet--Soulé \cite[Proposition 5]{ivorrarealii}, which agrees with the $p$-adic Chern class map of Soulé \cite[II.2.3]{soule1979k} up to nonzero scalar factor \cite[p. 289]{levine1989indecomposable}.
\end{numpar}

\begin{proposition}\label{prop:EtaleMotGalIsIsomorphicToMTCompletion}
  Let $p$ be an odd prime. The functor $\realptil_{\Q_p}$ is an equivalence.
\end{proposition}
\begin{proof}
  Since the second extension groups of both categories vanish \eqref{eq:ExtMTNumberField}, \eqref{eq:mtcglExt}, it suffices to show that $\realptil_{1,n}$ is bijective for every $n$ by \cref{prop:MTCatEquivalenctCriterion} (2). For $n \leq 1$, there is nothing to prove because both the domain and codomain are zero \eqref{eq:RankKGroupSInteger}. For $n \geq 2$, the $p$-adic Chern class map is known to be an isomorphism by \cite[Theorem 1]{soule2006higher}.
\end{proof}

\begin{numpar}\label{par:LocalizationArgument}
  The localization morphisms are far more difficult to analyze. 
  The target of the localization map, $\homol^1_{ \bkf}(G_{\Q_p}, \Q_p(n))$, is one-dimensional for every $n\geq 1$ (\cref{par:MTRepLocal}). The source is one-dimensional for odd $n \geq 3$, and zero otherwise. \emph{Schneider's conjecture}, or the \emph{higher Leopoldt conjecture}, asserts that the localization maps are injective \cite[Conjecture 3.5]{nickel}.
\end{numpar}

\begin{conjecture}[{Schneider's conjecture with rational coefficients for $(\Q, p, n)$, \cite{schneider}}]\label{conj:Schneider}
  For an odd prime $p$ and a nonzero integer $n$, the localization map
  \[\loc^p_{1,n} \colon \homol^1_{ \bkf}(G_{\Z[1/p]}, \Q_p(n))\lra \homol^1_{ \bkf}(G_{\Q_p}, \Q_p(n))\]
  is injective.
\end{conjecture}

\begin{remark}\label{rem:Schneideretc}
  Let $p$ be an odd prime. 
  \begin{enumerate}
    \item Soulé proved the injectivity for $n<0$. For odd $n \geq 3$, the conjecture is equivalent to $L_p(n, \omega^{1-n}) \neq 0$, where $\omega$ is the Teichmüller character, and $L_p$ denotes the Kubota--Leopoldt $p$-adic $L$-function \cite[Theorem 4.12]{nickel}. By \cite[\S 3.3]{soule2006higher}, this holds when $p$ is an odd regular prime or $(p-1)\mid  (n-1)$.

    \item Furusho \cite{furusho2004p} introduced $p$-adic multiple zeta values $\zeta_\pF(k_1,\dots,k_m)$, which lie in $\Q_p$ (\cref{par:FurushopMZV}). In depth one, these values agree with values of the Kubota--Leopoldt $p$-adic $L$-function up to a nonzero rational multiple \cite[Examples 2.19 (2.3)]{furusho2004p}:
    \[\zeta_\pF(n) = \frac{p^n}{p^n-1}L_p(n, \omega^{1-n}) \quad \text{for $n>1$}.\]
    Thus, the nonvanishing of $L_p(2k+1, \omega^{-2k})$ is equivalent to that of $\zeta_\pF(2k+1)$.
  \end{enumerate}
\end{remark}

  \begin{corollary}\label{cor:SchneiderAndFaithfulFlatness}
    Fix an odd prime $p$. The following conditions are equivalent.
    \begin{enumerate}
      \item Schneider's conjecture holds for odd integers greater than $1$.
      \item Every $L_p(2k+1, \omega^{-2k})$ is nonzero for $k\geq 1$.
      \item Every $\zeta_\pF(2k+1)$ is nonzero for $k\geq 1$.
      \item The morphism $\mtgcris_{\Q_p} \lra \mtgcris_{\Z[1/p]}$ of affine group schemes over $\Q_p$ induced by localization is faithfully flat.
    \end{enumerate}
  These conditions hold when $p$ is an odd regular prime.
\end{corollary}
\begin{proof}
  We have already explained the equivalence of (1)--(3) in \cref{conj:Schneider,rem:Schneideretc}. The equivalence of (1) and (4) follows from the first part of \cref{prop:MTCatEquivalenctCriterion}.
\end{proof}

\subsection{Prounipotent fundamental groups}\label{subsec:Prounipotent}
Using Tannakian formalism, we can associate four types of prounipotent fundamental groups and path torsors to a curve: Betti, de Rham, $\ell$-adic étale, and rigid. We recall their definitions briefly and list the properties needed below. We refer readers to \cite{furushotannakian}, \cite{deligneminusthreepoints} for the general theory.

\begin{numpar}\label{par:FundamentalGroups}
  In what follows, we focus on the two cases $\displaystyle X = \projsp^1_\Q\setminus\{0, 1, \infty\} = \Spec \Q\left[t^{\pm1}, \frac{1}{t-1}\right]$ and $X = {\Gm}_{,\Q} = \Spec \Q[t^{\pm1}]$. Let $T_0$ be the tangent space of $\projsp^1_{\Q}$ at $0$ with local parameter $t_0$ induced from $t$, and let $b_0 = \tangzero$ be the point $t_0 = 1$ of $T_0$. Similarly, let $T_1$ be the tangent space of $\projsp^1_{\Q}$ at $1$ with local parameter $t_1$ induced from $1-t$, and let $b_1 = \tangone$ be the point $t_1 = 1$ of $T_1$. Let $b$ and $b'$ be ordinary or tangential $\Q$-valued points of $X$.

  The path torsor $\pi^\placeholder_1(X;b,b')$ ($\placeholder \in \{\mathrm{Bti}, \mathrm{dR}, \ell\text{-ét}, \mathrm{rig}\}$) parametrizes symmetric monoidal isomorphisms between the two fiber functors in the corresponding Tannakian categories \cite{deligneminusthreepoints,furushotannakian}.
  \begin{center}
  \begin{tabular}{@{}ll@{}}
  Betti & unipotent $\Q$-local systems on $X(\C)$\\
  de Rham & unipotent algebraic integrable connections on $X$\\
  $\ell$-adic étale & unipotent $\Q_\ell$-local systems on $X_{\overline{\Q}}$\\
  rigid & unipotent overconvergent isocrystals on $\mathcal{X}_{\F_p}$ over $\Q_p$
  \end{tabular}
  \end{center}
  In the rigid setting, we use the standard integral model $\mathcal{X}= {\Gm}_{,\Z_p}$ or $\tripod[\Z_p]$, and assume $b$ and $b'$ to be integral base points with well-defined reduction. The canonical de Rham path $d_{b,b'}$ and the unique Frobenius-invariant path $c_{b,b'}$ respect path composition and inversion. 
\end{numpar}

\begin{numpar}\label{par:FundamentalGroupLieAlgebraHopfAlgebra}
  Let $X$ be $\projsp^1_{\Q}\setminus\{0,1,\infty\}$ or ${\Gm}_{,\Q}$ as in the previous paragraph. For each $\placeholder \in \{\mathrm{Bti}, \mathrm{dR}, \ell\text{-ét}, \mathrm{rig}\}$ and a base point $b$, we write $\pi^\placeholder_1(X; b)$ for the proalgebraic group $\pi^\placeholder_1(X; b, b)$, which we call the \emph{fundamental group}. The scheme $\pi^\placeholder_1(X; b, b')$ is a right $\pi^\placeholder_1(X; b)$-torsor and a left $\pi^\placeholder_1(X; b')$-torsor.
  
  The Lie algebra of $\pi^\placeholder_1(X; b)$ is denoted by $\mathfrak{p}^\placeholder(X; b)$ and called the \emph{fundamental Lie algebra}. Furthermore, let $\mathcal{H}^\placeholder(X; b, b')$ be the coordinate ring of $\pi^\placeholder_1(X; b, b')$. We write $\mathcal{H}^\placeholder(X; b)$ for $\mathcal{H}^\placeholder(X; b, b)$, which has a structure of a commutative Hopf algebra, and is called the \emph{fundamental Hopf algebra}. Its dual ${\mathcal{H}}^\placeholder(X;b)^\vee$ is a cocommutative complete Hopf algebra.

  These algebraic structures are linked in the following way.
\end{numpar}

\begin{proposition}[{\cite[3.3.4, 3.3.5]{bgf}}]\label{prop:GroupLieHopf}
  Let $U = \Spec H$ be a prounipotent affine group scheme over a field $k$ of characteristic zero, and let $\lie{u}$ be its Lie algebra. Assume that $\lie{u}/[\lie{u},\lie{u}]$ is finite-dimensional. Then we have the following isomorphisms
  \begin{align*}
    H^\vee \cong \widehat{U}(\lie{u}),\quad
    U(k) \cong \Grp(H^\vee),\quad
    \lie{u} \cong \Prim(H^\vee),
  \end{align*}
  where $\widehat{U}(\lie{u})$ denotes the completion of the universal enveloping algebra $U(\lie{u})$ with respect to its augmentation ideal, and $\Grp(H^\vee)$ and $\Prim(H^\vee)$ denote the sets of group-like and primitive elements of the complete Hopf algebra $H^\vee$, respectively. The usual $\log$ and $\exp$ series give bijections between $\Grp(H^\vee)$ and $\Prim(H^\vee)$.
\end{proposition}

\begin{example}[Shuffle Hopf algebra]\label{example:ShuffleHopfAlgebra}
  Let $k$ be a field. We write $k\langle x_1, \dots, x_n\rangle_\shuffle$ for the \emph{shuffle Hopf algebra} in variables $x_1,\dots,x_n$ (see \cite[Example 3.64 and 3.73]{bgf} for its definition and details). Its dual is the complete Hopf algebra $k\llangle X_1, \dots, X_n\rrangle$ of noncommutative formal power series in variables $X_1,\dots,X_n$, where $X_i$ is dual to $x_i$.
\end{example}

\begin{numpar}\label{par:BettiFundamentalGroupOfProjectiveLineMinusFinitePoints}
  Let us describe the Betti fundamental group of the projective line minus finitely many points. For $X = \projsp_\Q^1 \setminus S$ with $S$ a nonempty finite set of rational points, its topological fundamental group $\Gamma = \pitop(X(\C);b)$ is a free group on $n=\lvert S \rvert -1$ generators; let $\gamma_{1},\dots, \gamma_n$ be the generators. The Betti fundamental group of $X$ is the prounipotent completion of $\Gamma$. Let $I\subseteq \Q[\Gamma]$ be the augmentation ideal of the group algebra. We have the following isomorphisms
  \[\hbetti(X;b)^\vee \cong \lim_m \Q[\Gamma]/I^m \cong \Q\llangle X_1, \dots, X_n\rrangle;\quad \gamma_i \longmapsto \exp(X_i)= \sum_{k=0}^\infty \frac{X_i^k}{k!}\]
  by \cite[Proposition 3.228]{bgf} and \cite[Proposition 8.4.1]{fressegt}. 

  On $X = \tripod[\Q]$ take three topological paths: two positive loops $\gamma_0 \colon \tangzero \leadsto \tangzero$, $\gamma_1' \colon \tangone \leadsto \tangone$, and the straight path $\dch \colon \tangzero \leadsto \tangone$. Set $\gamma_1 := \dch^{-1} \cdot \gamma'_1 \cdot \dch$.

  \begin{center}
  \begin{tikzpicture}[
    scale=0.6,
    x=6cm,y=2.8cm,
    >={Stealth[length=2mm]},
    loop/.style={
      thick,
      postaction={decorate},
      decoration={markings,
        mark=at position 0.30 with {\arrow{>}},
        mark=at position 0.72 with {\arrow{>}}}
    },
    directed/.style={
      thick,
      postaction={decorate},
      decoration={markings,
        mark=at position 0.50 with {\arrow{>}}}
    }
  ]
    % Straight path, oriented from 0 to 1.
    \draw[directed] (0,0) -- (1,0);
    \node[above] at (0.5,0.04) {$\dch$};

    % Counterclockwise loop based tangentially at 0 toward 1.
    \draw[loop]
      (0,0)
      .. controls (0.35,0) and (0.35,0.70) .. (0,0.70)
      .. controls (-0.55,0.70) and (-0.55,-0.70) .. (0,-0.70)
      .. controls (0.35,-0.70) and (0.35,0) .. (0,0);
    \node at (-0.16,0.85) {$\gamma_0$};

    % A half-turn of the first loop preserves counterclockwise orientation.
    % This loop is based tangentially at 1 toward 0.
    \draw[loop]
      (1,0)
      .. controls (0.65,0) and (0.65,-0.70) .. (1,-0.70)
      .. controls (1.55,-0.70) and (1.55,0.70) .. (1,0.70)
      .. controls (0.65,0.70) and (0.65,0) .. (1,0);
    \node at (1.16,0.85) {$\gamma'_1$};

    % Tangential base-point vectors (drawn short for clarity).
    \draw[->,very thick,red] (0,0) -- (0.25,0);
    \draw[->,very thick,red] (1,0) -- (0.75,0);
    \node[below,red] at (0.14,-0.10) {$\tangzero$};
    \node[below,red] at (0.86,-0.10) {$\tangone$};

    % Hollow circles indicate the excluded points.
    \draw[fill=white,thick] (0,0) circle[radius=1.5pt];
    \draw[fill=white,thick] (1,0) circle[radius=1.5pt];
    \node[below left] at (0,-0.025) {$0$};
    \node[below right] at (1,-0.025) {$1$};
  \end{tikzpicture}
  \end{center}

  We take $\gamma_0$ as the generator of $\pitop(\C\setminus\{0\};\tangzero)$ and $\gamma_0, \gamma_1$ as the generators of $\pitop(\C\setminus\{0,1\};\tangzero)$. This gives the following isomorphisms.
  \begin{align*}
    & \hbetti(\Gm; \tangzero)^\vee \cong \Q\llangle X_0\rrangle,\quad
     \hbetti(\tripod[\Q]; \tangzero)^\vee \cong \Q\llangle X_0, X_1\rrangle.
  \end{align*}
  In particular, we have the following embedding for each $\Q$-algebra $k$.
  \[j' \colon \pibetti(\tripod[\Q];\tangzero)(k) \lra k\llangle X_0, X_1 \rrangle.\]
\end{numpar}

\begin{numpar}\label{par:deRhamFundamentalGroupOfProjectiveLineMinusFinitePoints}
  Let us describe the de Rham fundamental group of the projective line minus finitely many points. Let $S =\{s_1,\dots, s_{n}, s_{n+1} = \infty\}$ be a finite subset of $\projsp^1_{\Q}(\Q)$ containing $\infty$, and set $X = \projsp^1_\Q \setminus S$. Take an ordinary or tangential base point $b$ of $X$. Then, the 1-forms $\omega_{s_i}=\mathrm{d}t/(t-s_i)$ for $i=1,\dots,n$ form a basis of $\homol^1_\dR(X)$. The de Rham fundamental Lie algebra $\pedr(X;b)$ is canonically identified with the completed free Lie algebra generated by $\homol^1_\dR(X)^\vee$ \cite[12.10]{deligneminusthreepoints}. Writing $y_s$ for $\omega_s$ and $Y_s$ for $\omega_s^\vee$, we thus obtain isomorphisms
  \[\hdr(X;b) \cong \Q\langle y_{s_1},\dots,y_{s_n} \rangle_\shuffle,\quad \hdr(X;b)^\vee \cong \Q\llangle Y_{s_1},\dots,Y_{s_n} \rrangle,\]
  which respect the grading \cite[Proposition 3.409]{bgf}. Identifying path torsors with fundamental groups via the canonical de Rham path, we also obtain an isomorphism
  \[\hdr(X;b,b') \cong \Q\langle y_{s_1},\dots,y_{s_n} \rangle_\shuffle.\]

  For the two curves of interest $X =\Gm$ or $\tripod$, we fix embeddings
  \begin{align*}
    &j \colon \pidr(\Gm; \tangzero)(k) \lra k\llangle Y \rrangle,\\
    &j \colon \pidr(\tripod; \tangzero)(k) \lra k\llangle Y_0, Y_1 \rrangle,
  \end{align*}
  and extend them to arbitrary path torsors with base points $b$ and $b'$ by
  \begin{align}
    j \colon \pidr(X; b,b')(k) \lra k\llangle Y \rrangle \text{ or } k\llangle Y_0, Y_1 \rrangle; \quad \gamma \longmapsto j(d_{b',\tangzero}\cdot \gamma \cdot d_{\tangzero, b}).\nonumber
  \end{align}
  We often implicitly identify each de Rham path with its corresponding formal power series through this map.
\end{numpar}

\begin{numpar}\label{par:MotivicFundamentalGroups}
  The fundamental groups and path torsors of ${\Gm}_{,\Q}$ and $\projsp^1_\Q \setminus\{0, 1, \infty\}$ are motivic in the following sense. Let $X$ be either ${\Gm}_{,\Q}$ or $\projsp^1_{\Q}\setminus\{0, 1, \infty\}$. For $b, b' \in \{\tangzero, \tangone, 2\}$, one has an algebra object $\hmot(X; b, b') \in \Ind(\MT(\Z[1/2]))$ and a Lie algebra object $\pemot(X; b) \in \Pro(\MT(\Z[1/2]))$, and we have canonical isomorphisms of algebras and Lie algebras
  \begin{align*}
    &\mathrm{R}^\placeholder(\hmot(X; b, b')) \cong \mathcal{H}^\placeholder(X; b, b'),\quad
    \mathrm{R}^\placeholder(\pemot(X; b)) \cong \mathfrak{p}^\placeholder(X; b)
  \end{align*}
  for each $\placeholder \in \{\mathrm{Bti}, \mathrm{dR}, \ell\text{-ét}\}$. When $b$ and $b'$ belong to $\{\tangzero, \tangone\}$, $\hmot(X; b, b')$ and $\pemot(X; b)$ belong to $\Ind(\MT(\Z))$ and $\Pro(\MT(\Z))$, respectively\footnote{The auxiliary point 2 is used only in the proof of \cref{lem:TwoFrobeniiAgree}. Otherwise, we only treat tangential base points.}. The isomorphisms above are compatible with the composition and inversion of paths \cite[Théorème 4.4, Proposition 4.17, Remarque 4.18]{delgon}. Furthermore, $\hmot(X; b)$ is a Hopf algebra object in $\Ind(\MT(\Z[1/2]))$, and $\hmot(X; b, b')$ is equipped with coactions by $\hmot(X; b)$ and $\hmot(X; b')$ internal to $\Ind(\MT(\Z[1/2]))$ making it a torsor object in an appropriate sense. 
  In particular \cite[\S 14]{deligneminusthreepoints}, for $b \in \{\tangzero, \tangone, 2\}$, we have
  \begin{align*}
    &\hmot(\Gm; b) \cong \Sym \Q(-1),\quad
    \pemot(\Gm; b) \cong \Q(1).
  \end{align*}

  Since the de Rham realization of $\hmot(\tripod[\Q]; b, b')$ is concentrated in nonnegative degrees (\cref{par:deRhamFundamentalGroupOfProjectiveLineMinusFinitePoints}), so are the weights of $\hmot(\tripod[\Q]; b, b')$, that is, $\hmot(\tripod[\Q]; b, b')$ is a filtered union of iterated extensions of $\Q(n)$ with $n\leq0$. In particular, we have a canonical isomorphism
  \begin{align*}
    &\gr^W_{2}(\hmot(\tripod[\Q]; b)) \cong \Q(-1)^{\oplus 2} \quad \text{\cite[\S 16]{deligneminusthreepoints}}.%,\\
    %&\gr^W_{2n}(\hmot(\tripod[\Q]; b)) \cong \left(\gr^W_{2}(\hmot(\tripod[\Q]; b))\right)^{\otimes n} \cong \Q(-n)^{\oplus 2^n}.
  \end{align*}
  %The second one is induced by the $n$-fold coproduct of $\hmot(\tripod[\Q]; b)$.
  
  Under the isomorphism $\hdr(\tripod[\Q]; b, b') \cong \Q\langle y_0, y_1\rangle_\shuffle$ from \cref{par:deRhamFundamentalGroupOfProjectiveLineMinusFinitePoints}, $W_{2n}\hdr(\tripod[\Q]; b,b')$ is the space spanned by words of length at most $n$, and $F^{p}\hdr(\tripod[\Q]; b,b')$ is the space spanned by words of length at least $p$.

  For the $\ell$-adic étale realization, we define a right $G_\Q$-action on $\hlet(X; b, b')$ by $x^\sigma = \sigma^{-1}(x)$ for $\sigma \in G_\Q$ and $x \in \hlet(X; b, b')$. This action endows $\pilet(X; b, b')$ and $\pelet(X; b)$ with a left $G_\Q$-action. 
\end{numpar}

\begin{numpar}\label{par:LocalMonodromy}
  A tangential base point allows us to study local monodromy. Recall that $T_p$ denotes the tangent space at $p \in \projsp^1_{\Q}$. For each $\placeholder \in \{\mathrm{Bti}, \mathrm{dR}, \ell\text{-}\et\}$ and $i=0,1$, there exist morphisms of affine group schemes
  \begin{align*}
    & \mu^\placeholder_i \colon \pi_1^\placeholder(T_i\setminus\{0\}; 1) \lra \pi_1^\placeholder(\tripod[\Q]; b_i),
  \end{align*}
  each of which is described in \cite[\S 15]{deligneminusthreepoints}. As for the de Rham fundamental groups, under the embeddings in \cref{par:deRhamFundamentalGroupOfProjectiveLineMinusFinitePoints}, $\mu_i^{\dR}$ corresponds to the inclusion
  $\Q\llangle Y_i \rrangle \lra \Q\llangle Y_0, Y_1\rrangle$.

  The Betti versions are compatible with topological local monodromy maps
  \begin{align*}
    \mu^{\mathrm{top}}_i \colon \pitop(\C\setminus\{0\};1) \lra \pitop(\C\setminus\{0,1\}; b_i),
  \end{align*}
  which send the positive generators to $\gamma_0$ and $\gamma'_1$ of \cref{par:BettiFundamentalGroupOfProjectiveLineMinusFinitePoints}, respectively.
  
  The maps $\mu_i^\placeholder$ are motivic in that the induced maps on coordinate rings are obtained as realizations of morphisms
  \begin{align*}
    & \mu^{\mathrm{mot}}_i \colon \hmot(\tripod[\Q]; b_i) \lra \hmot(T_i\setminus\{0\}; 1)
  \end{align*}
  in $\Ind(\MT(\Z))$. The analogous statement holds for the Lie algebras. 
\end{numpar}

\subsection{Motivic multiple zeta values}\label{subsec:ComplexMotivicMZV}
For brevity, we write $\piplaces{i}{j}$ for $\pi_1^{\placeholder}(\tripod; b_i, b_j)$ for $\placeholder \in \{\mathrm{Bti}, \mathrm{dR}, \ell\text{-ét}, \mathrm{rig}, \mathrm{mot}\}$ and $i,j \in \{0,1,2\}$, where $b_0 = \tangzero$, $b_1 = \tangone$, $b_2=2$. Similarly, we write $\peplaces{i}{i}$ for the fundamental Lie algebras, and $\hplaces{i}{j}$ for the coordinate rings of the path torsors. We introduce the motivic version of multiple zeta values as defined by Brown \cite[Definition 4.1]{brownsinglevalued}. 

\begin{numpar}\label{par:ClassicalMZV}
  The topological path $\dch$ defined in \cref{par:BettiFundamentalGroupOfProjectiveLineMinusFinitePoints} determines a $\Q$-valued point of the Betti path torsor $\pibettioi$, which is denoted by the same symbol. This is a morphism of $\Q$-algebras
  \[\dch \colon \hbettioi \lra \Q,\]
  which we regard as an element of ${\hbettioi}^\vee$.
  Since $\hmotoi$ is an ind-mixed Tate motive, each $w \in \hdroi = \realdr(\hmotoi)$ is contained in $\realdr(M)$ for some subobject $M$ of $\hmotoi$ belonging to $\MT(\Z)$. The triple $[M, w, \dch|_{\realb(M)}]$ determines an element of the algebra $\Pmot(\Z)$ of motivic periods (\cref{def:Periods}). This element does not depend on the choice of $M$, so we write $[\hmotoi, w, \dch]$. 
\end{numpar}

\begin{lemma}\label{lem:MotivicMZVDefinition}
  The map
  \[\zeta^{\mot} \colon \hdroi \cong \Q\langle y_0, y_1 \rangle_\shuffle \lra \Pmot(\Z);\quad w \longmapsto [\hmotoi, w, \dch]\]
  is a morphism of $\Q$-algebras.
\end{lemma}
\begin{proof}
  The proof is the same as that of \cref{lem:pHMotivicMZVDefinition} below.
\end{proof}

\begin{definition}\label{def:MotivicMZV}
  \begin{enumerate}
    \item Let $\indx{k} = (k_1,\dots, k_m)$ be an index (a sequence of positive integers). The \emph{motivic multiple zeta value} $\zeta^\mot(\indx{k})$ for the index $\indx{k}$ is the motivic period
    \[\zeta^{\mot}(\indx{k}) := (-1)^m\zeta^\mot(y_0^{k_m -1}y_1 y_0^{k_{m-1} -1}y_1 \cdots y_0^{k_1 -1}y_1) \in \Pmot(\Z).\]
    We set $\zeta^\mot(\varnothing) = 1$ for the empty sequence $\varnothing$.

    \item The \emph{algebra of motivic multiple zeta values} is the image of the morphism $\zeta^\mot$, and is denoted by $\zetamot$. This forms a $\Q$-subalgebra of $\Pmot(\Z)$ by virtue of \cref{lem:MotivicMZVDefinition}.

    \item Let $n$ be a nonnegative integer. We define the \emph{weight-$n$ part} $\zetamot_n$ of $\zetamot$ to be the $\Q$-vector subspace of $\zetamot$ spanned by those $\zeta^\mot(k_1,\dots,k_m)$ with $k_1+\cdots + k_m = n$.
  \end{enumerate}
\end{definition}

\begin{remark}\label{rem:MotivicMZVRemarks}
  \begin{enumerate}
    \item This definition of motivic multiple zeta values is the one employed in \cite[Definition 4.1]{brownsinglevalued}, and can be shown to be equivalent to that of \cite[Definition 2.1]{brown2012mixed}.

    \item A nonempty index $\indx{k} = (k_1,\dots, k_m)$ is said to be \emph{admissible} if $k_m \geq 2$. For an admissible index $\indx{k}$, the realization of $\zeta^\mot(\indx{k})$ is the ordinary multiple zeta value \cite[Proposition 2.21]{furushotannakian}:
    \[\zeta(\indx{k}) = \sum_{0 < n_1 < \cdots < n_m} \frac{1}{n_1^{k_1}\cdots n_m^{k_m}} \in \R.\]
    If $k_m = 1$, the realization of $\zeta^\mot(\indx{k})$ is the shuffle-regularized multiple zeta value. See \cite[\S 1.7]{bgf}.

    \item All multiple zeta values can be organized into a generating series called the \emph{Drinfeld associator} $\Phi(Y_0, Y_1) \in \C\llangle Y_0, Y_1\rrangle$. It is the image of $\dch$ under the embedding
    \[\pibettioi(\C) \cong \pidroi(\C) \overset{j}{\hookrightarrow} \C\llangle Y_0, Y_1\rrangle.\]
    One can check that
    \[\zeta(k_1,\dots,k_m) = (-1)^m \coeff(\Phi(Y_0,Y_1), Y_0^{k_m-1}Y_1\cdots Y_0^{k_1-1}Y_1),\]
    where $\coeff(F, w)$ denotes the coefficient of $w$ in $F$ for a formal power series $F$ and a monomial $w$. See \cite{furushotannakian} for a detailed account of the Tannakian treatment of associators.
  \end{enumerate}
\end{remark}

\section{Main results}\label{sec:main}
\subsection{$p$-adic Hodge multiple zeta values}\label{subsec:pHMZV}
In what follows, fix an odd prime $p$ and embeddings $\overline{\Q} \lra \C$ and $\overline{\Q} \lra \overline{\Q_p}$. These data determine an $\ell$-power compatible system of roots of unity $\epsilon_\ell = (\exp(2\pi i /\ell^n))_{n\geq 0}$ for each prime $\ell$, and accordingly Fontaine's $t$ (\cref{par:FontainePeriod}). We employ $\epsilon_\ell$ as a basis of $\Q_\ell(1)$. The latter embedding also determines an injection $G_{\Q_p} \lra G_{\Q}$.

\begin{lemma}\label{lem:pHMotivicMZVDefinition}
  Let $\gamma \in \pipetoi(\Q_p)$ be a $p$-adic étale path. The map
  \[\zeta^{\mot,\gamma}_{\pH} \colon \hdroi\tensor_{\Q} \Q_p \cong \Q_p\langle y_0, y_1 \rangle_\shuffle \lra \Pmotph(\Z);\quad w \longmapsto [\hmotoi, w, \gamma]\]
  is a morphism of $\Q_p$-algebras. Here, we regard $\gamma \colon \hpetoi \lra\Q_p$ as an element of ${\hpetoi}^\vee$.
\end{lemma}
\begin{proof}
  Writing $\nabla^\vee$ for the complete comultiplication of ${\hpetoi}^\vee$ induced by multiplication of the algebra $\hpetoi$, we have
  \begin{align}
    \nabla^\vee(\gamma) = \gamma \comptensor \gamma, \label{eq:DCHGrouplike}
  \end{align}
  because $\gamma$ is a morphism of algebras.

  Since $\zeta_{\pH}^{\mot,\gamma}$ is a morphism of $\Q_p$-vector spaces and $1$ is sent to $1$, we only need to show that $\zeta_{\pH}^{\mot,\gamma}$ preserves products. Let $w, w'$ be two elements of $\Q_p\langle y_0, y_1 \rangle_\shuffle$. Then we have
  \[\zeta_{\pH}^{\mot,\gamma}(w)\cdot \zeta_{\pH}^{\mot,\gamma}(w') = [\hmotoi \otimes \hmotoi, w \otimes w', \gamma \comptensor \gamma].\]
  The multiplication map $\nabla\colon  \hmotoi \otimes \hmotoi \lra \hmotoi$ takes $w \otimes w'$ to $w \shuffle w'$, and by \eqref{eq:DCHGrouplike}, the pullback of $\gamma$ along $\nabla$ is $\gamma \comptensor \gamma$. We thus obtain
  \[[\hmotoi \otimes \hmotoi, w \otimes w', \gamma \comptensor \gamma] = [\hmotoi, w \shuffle w', \gamma] = \zeta_\pH^{\mot,\gamma} (w \shuffle w')\]
  from the definition of the algebra of periods described in \cref{par:IsomTorsorCoordinateRing}.
\end{proof}

\begin{definition}\label{def:MotivicpHMZV}
  \begin{enumerate}
    \item We write $\dch^p \in \pipetoi(\Q_p)$ for the $p$-adic étale path corresponding to the Betti path $\dch$ via the Artin comparison $\pibettioi\tensor_{\Q}\Q_p \cong \pipetoi$ (\cref{par:ComparisonMTNumberField}).

    \item Let $\indx{k} = (k_1,\dots, k_m)$ be an index, and let $\gamma \in \pipetoi(\Q_p)$ be a $p$-adic étale path. The \emph{motivic $p$-adic Hodge multiple zeta value} $\zeta^{\mot,\gamma}_{\pH}(\indx{k})$ for the index $\indx{k}$ with respect to $\gamma$ is the motivic $p$-adic Hodge period
    \begin{align*}
      \zeta^{\mot,\gamma}_\pH(\indx{k}) 
      &:= (-1)^m\zeta^{\mot,\gamma}_\pH(y_0^{k_m -1}y_1 y_0^{k_{m-1} -1}y_1 \cdots y_0^{k_1 -1}y_1)\\
      &= (-1)^m[\hmotoi, y_0^{k_m -1}y_1 y_0^{k_{m-1} -1}y_1 \cdots y_0^{k_1 -1}y_1, \gamma] \in \Pmotph(\Z).
    \end{align*}
    We set $\zeta^{\mot,\gamma}_\pH(\varnothing) = 1$ for the empty sequence $\varnothing$. When $\gamma = \dch^p$, we simply write $\zeta^{\mot}_\pH(\indx{k})$ instead of $\zeta^{\mot,\dch^p}_\pH(\indx{k})$. The realizations of $\zeta_\pH^{\mot,\gamma}(\indx{k})$ and $\zeta^{\mot}_\pH(\indx{k})$ are denoted by $\zeta_\pH^\gamma(\indx{k})$ and $\zeta_\pH(\indx{k})$, respectively. We call $\zeta^\gamma_\pH(\indx{k})$ the \emph{$p$-adic Hodge multiple zeta value} with respect to $\gamma$. 

    \item The \emph{algebra of motivic $p$-adic Hodge multiple zeta values} is the image of the morphism $\zeta^\mot_\pH$, and denoted by $\zetamot_\pH$. This is a $\Q_p$-subalgebra of $\Pmotph(\Z)$. The \emph{algebra of $p$-adic Hodge multiple zeta values} is the image of $\zetaalg^\mot_\pH$ under the realization morphism, and denoted by $\zetaalg_{\pH}$. This is a $\Q_p$-subalgebra of $\Bdr$.

    \item Let $n$ be a nonnegative integer. We define the \emph{weight-$n$ part} $\zetamot_{\pH, n}$ of $\zetamot_\pH$ to be the $\Q_p$-vector subspace of $\zetamot_\pH$ spanned by those $\zeta^\mot_\pH(k_1,\dots,k_m)$ with $k_1+\cdots + k_m = n$.
  \end{enumerate}
\end{definition}

\begin{proposition}\label{prop:TwoMotivicMZVIsomorphic}
  The isomorphism
    $\Theta \colon \Pmot(\Z)\tensor_{\Q} \Q_p \cong \Pmotph(\Z)$
  of \eqref{eq:ArtinComparisonPeriodAlgebra} restricts to an isomorphism
  $\Theta \colon \zetamot\tensor_{\Q} \Q_p \cong \zetamotph.$
\end{proposition}
\begin{proof}
  The isomorphism $\Theta$ takes $[\hmotoi, w, \dch]$ to $[\hmotoi, w, \dch^p]$ for each $w \in \hdroi$, so the assertion follows.
\end{proof}

\begin{remark}\label{rem:ZagierDimensionConjecture}
  Define the sequence $d_n$ by
    \begin{align*}
      d_0 = 1,\quad
      d_1 = 0,\quad
      d_2 = 1,\quad
      d_k = d_{k-2} + d_{k-3} \quad (k \geq 3).
    \end{align*}
  It follows from the proposition above and \cite[Theorem 1.1]{brown2012mixed} that we have $\dim_{\Q_p} \zetaalg_{\pH,n} \leq d_n$. As in the case of ordinary multiple zeta values, one may ask whether the sum of the weight spaces is a direct sum and whether equality holds in the dimension bound for every $n$. This question is equivalent to Schneider's conjecture, or the higher Leopoldt conjecture (\cref{conj:Schneider,thm:GrothendieckPeriodConjectureForpAdicHodgePeriods}). We later prove that these statements hold when $p$ is an odd regular prime (\cref{cor:ZagierDimensionConjectureOddRegular}).
\end{remark}

\begin{proposition}\label{prop:pHMZVBcrisplus}
  For each element $w \in \Q_p\langle y_0, y_1\rangle_\shuffle$ and $p$-adic étale path $\gamma \in \pipetoi(\Q_p)$,  $\zeta^\gamma_\pH(w)$ belongs to $\Bcr^+$.
\end{proposition}
\begin{proof}
  Since $\hmotoi$ belongs to $\Ind(\MT(\Z))$, its $p$-adic étale realization is an ind-crystalline representation \cite[Theorem 2.2.3]{chaunv}. The assertion follows from \cref{lem:MixedTateCrystallineRepBcrisplus}, since $\hmotoi$ is a filtered union of iterated extensions of $\Q(n)$ with $n\leq 0$ (\cref{par:MotivicFundamentalGroups}).
\end{proof}

\begin{numpar}\label{par:pHDrinfeldAssociator}
  The $p$-adic Hodge multiple zeta values can be organized into a generating series analogous to the Drinfeld associator in the classical case (\cref{rem:MotivicMZVRemarks}). The $p$-adic Hodge-theoretic comparison isomorphism induces an isomorphism of affine schemes compatible with Galois action and Frobenius:
  \[{}_i\Pi_j^{p\text{-ét}} \tensor_{\Q_p}\Bcr \cong {}_i\Pi_j^{\dR} \tensor_{\Q}\Bcr\]
  for $i,j \in \{0,1\}$. We define the \emph{$p$-adic Hodge associator} $\Phi^\gamma_\pH(Y_0, Y_1)$ with respect to a $p$-adic étale path $\gamma \in \pipetoi(\Q_p)$ to be the image of $\gamma\in \pipetoi(\Bcr)$ under the embedding
  \[\pipetoi(\Bcr) \cong \pidroi(\Bcr) \overset{j}{\hookrightarrow} \Bcr\llangle Y_0, Y_1\rrangle.\]
  It can be shown that the coefficient of a monomial $w$ in $\Phi^\gamma_\pH(Y_0, Y_1)$ is $\zeta^\gamma_\pH(w)$. When $\gamma = \dch^p$, we write $\Phi_\pH(Y_0, Y_1)$ instead of $\Phi^{\dch^p}_\pH(Y_0, Y_1)$.
\end{numpar}

\subsection{Relation to Wojtkowiak's \texorpdfstring{$\ell$}{\textell}-adic multiple zeta values}\label{subsec:RelationtoWojtkowiak}
Wojtkowiak's $\ell$-adic multiple zeta values are defined by comparing two $\ell$-adic étale paths differing by a Galois action \cite{wojtkowiak2004ladic}. In our context, these values are related to the Galois action on the $p$-adic Hodge multiple zeta values. In this paper, we employ the convention of \cite[Definition 2.32]{furushotannakian}.

\begin{numpar}\label{par:WojtkowiakMZVDefinition}
  Let $\ell$ be a prime. For $\sigma \in G_\Q$, we define the \emph{$\ell$-adic Ihara associator} $\Phi_\lwoj^\sigma(X_0, X_1)$ to be the image of $(\dch^\ell)^{-1}\cdot \sigma(\dch^\ell) \in \piletoo(\Q_\ell)$ under the embedding
  \[\piletoo(\Q_\ell) \cong \pibettioo(\Q_\ell) \overset{j'}{\hookrightarrow} \Q_\ell\llangle X_0, X_1\rrangle,\]
  where the first arrow is the Artin comparison (\cref{par:ComparisonMTNumberField}), and $j'$ is the embedding defined in \cref{par:BettiFundamentalGroupOfProjectiveLineMinusFinitePoints}.
  Let $\indx{k} = (k_1,\dots,k_m)$ be an index, and define \emph{Wojtkowiak's $\ell$-adic multiple zeta value} $\zeta^\sigma_\lwoj(\indx{k})$ by
  \[\zeta^\sigma_\lwoj(\indx{k}) = (-1)^m \coeff(\Phi_\lwoj^\sigma(X_0, X_1), X_0^{k_m -1}X_1 \cdots X_0^{k_1 -1}X_1) \in \Q_\ell.\]
\end{numpar}

\begin{numpar}\label{par:NoncommutativeGeneratorImage}
  The argument below is essentially the same as in \cite[2.22, 2.23]{furushotannakian}. The $p$-adic étale fundamental Hopf algebra $\hpetoo$ can be identified via the Artin comparison with $\Q_p\langle x_0, x_1 \rangle_\shuffle$ (\cref{par:BettiFundamentalGroupOfProjectiveLineMinusFinitePoints}), and the de Rham fundamental Hopf algebra $\hdroo$ can be identified with $\Q\langle y_0, y_1 \rangle_\shuffle$ (\cref{par:deRhamFundamentalGroupOfProjectiveLineMinusFinitePoints}). Furthermore, these two Hopf algebras become isomorphic after extending scalars to $\Bdr$ via $p$-adic Hodge theory. Taking duals, we obtain an isomorphism $c \colon \Bdr\llangle X_0, X_1 \rrangle \cong \Bdr\llangle Y_0, Y_1 \rrangle$.

  We first focus on $\Gm$. Let $c_0 \colon \Bdr\llangle X_0 \rrangle \cong \Bdr\llangle Y_0 \rrangle$
  be the isomorphism induced by the comparison of fundamental Hopf algebras of $\Gm$. Note the isomorphism $\pepet(\Gm;\tangzero) \cong \Q_p(1)$. As explained in \cref{par:ComparisonMTNumberField}, the Artin comparison takes the generator $\gamma_0$ of $\homol^{\mathrm{Bti}}_1(\Gm, \Q_p)$ to $\epsilon_p = (\exp(2\pi i/p^n))_n \in \Q_p(1)$. We have the following commutative diagram.

  \[
  \begin{tikzcd}[ampersand replacement=\&]
	{\pibetti(\Gm)(\Bdr)} \& {\displaystyle\pebetti(\Gm)\tensor_{\Q} \Bdr} \& {\displaystyle\Q_p(1)\tensor_{\Q_p} \Bdr} \& {\displaystyle\dieu_\dR(\Q_p(1))\tensor_{\Q_p} \Bdr} \\
	{\Grp(\Bdr\llangle X_0\rrangle)} \& {\Prim(\Bdr\llangle X_0\rrangle)} \&\& {\Prim(\Bdr\llangle Y_0\rrangle),} \\
	{\gamma_0} \& {\log(\gamma_0)\otimes 1} \& {\epsilon_p\otimes 1} \& {(\epsilon_p\otimes t^{-1})\otimes t} \\
	{\exp(X_0)} \& {X_0} \&\& {tY_0.}
	\arrow["\log", from=1-1, to=1-2]
	\arrow["\cong"', from=1-1, to=2-1]
	\arrow["\text{Artin}", from=1-2, to=1-3]
	\arrow["\cong"', from=1-2, to=2-2]
	\arrow["{\alpha^{-1}}", from=1-3, to=1-4]
	\arrow["\cong", from=1-4, to=2-4]
	\arrow["\log"', from=2-1, to=2-2]
	\arrow["{c_0}"', from=2-2, to=2-4]
	\arrow[maps to, from=3-1, to=3-2]
	\arrow[maps to, from=3-1, to=4-1]
	\arrow[maps to, from=3-2, to=3-3]
	\arrow[maps to, from=3-2, to=4-2]
	\arrow[maps to, from=3-3, to=3-4]
	\arrow[maps to, from=3-4, to=4-4]
	\arrow[maps to, from=4-1, to=4-2]
	\arrow[maps to, from=4-2, to=4-4]
  \end{tikzcd}
  \]

  We therefore conclude $c_0(X_0) = tY_0$ in $\Bdr\llangle Y_0\rrangle$. Since the local monodromy morphisms commute with the comparison, we conclude that $c(X_0) = tY_0$ also holds in $\Bdr\llangle Y_0, Y_1 \rrangle$.

  Tracing $\gamma_1 = \dch^{-1}\cdot \gamma'_1 \cdot \dch$ through the following diagram, we obtain $c(X_1) = t\Phi_\pH(Y_0, Y_1)^{-1}Y_1\Phi_\pH(Y_0, Y_1)$.

  \[\begin{tikzcd}[ampersand replacement=\&]
    {\pibettioo(\Bdr)} \& {\Bdr\llangle X_0, X_1 \rrangle} \\
    {\pidroo(\Bdr)} \& {\Bdr\llangle Y_0, Y_1 \rrangle}
    \arrow[hook, from=1-1, to=1-2]
    \arrow["\cong"', from=1-1, to=2-1]
    \arrow["c", from=1-2, to=2-2]
    \arrow[hook, from=2-1, to=2-2]
  \end{tikzcd}\]
\end{numpar}

\begin{remark}
  It follows immediately from the definition that $p$-adic Hodge multiple zeta values satisfy the motivic relations and hence the associator relations. Therefore, we have $\Phi_\pH(Y_0, Y_1)^{-1} = \Phi_\pH(Y_1, Y_0)$.
  Another explicit motivic identity is 
  \begin{align}
    \zeta_{\pH}(2k) = -\frac{(-24)^k B_{2k}}{2\cdot (2k)!}\zeta_\pH(2)^k \quad (k\geq 1)\label{eq:EvenpHZetaValues}
  \end{align}
  stated in \cite[Lemma 3.9]{brown2012decomposition}.
\end{remark}

\begin{numpar}\label{par:GaloisAction}
  The left action of $G_\Q$ on $\realp_{\Q_p}$ induces a left action on the isomorphism torsor $\Isomts_{\MT(\Z)_{\Q_p}}(\realdr_{\Q_p}, \realp_{\Q_p})$. This gives rise to the right $G_{\Q}$-action on $\Pmotph(\Z)$ described by $[M, x, y]^\sigma = [M, x, y \circ \sigma]$ for $\sigma \in G_{\Q}$, $M \in \MT(\Z)_{\Q_p}$, $x \in \realdr_{\Q_p}(M)$, and $y \in \realp_{\Q_p}(M)^\vee$.
  In particular, from the definition of the Galois action on paths (\cref{par:MotivicFundamentalGroups}), we have
  \[\zeta^{\mot}_\pH(\indx{k})^{\sigma^{-1}} = \zeta^{\mot, \sigma(\dch^p)}_\pH(\indx{k}).\]
  The following lemma yields
  \begin{align}
     \zeta^{\sigma(\dch^p)}_\pH(\indx{k}) = \sigma(\zeta_\pH(\indx{k})),\quad 
     \Phi^{\sigma(\dch^p)}_\pH = \sigma(\Phi_\pH) \label{eq:GaloisActionOnpHMZV}
  \end{align}
  for each $\sigma \in G_{\Q_p}$.
\end{numpar}

\begin{lemma}\label{lemma:Equivariance}
  For each $\sigma \in G_{\Q_p}$, the following diagram commutes.
  \[\begin{tikzcd}[ampersand replacement=\&]
    {\Pmotph(\Z)} \& \Bdr \\
    {\Pmotph(\Z)} \& \Bdr.
    \arrow["{\int_{p}}", from=1-1, to=1-2]
    \arrow["{(-)^{\sigma}}"', from=1-1, to=2-1]
    \arrow["{\sigma^{-1}}", from=1-2, to=2-2]
    \arrow[from=2-1, to=2-2]
  \end{tikzcd}\]
\end{lemma}
\begin{proof}
  By the definitions of the action and the realization morphism, $\displaystyle \int_{p}[M,x,y]^\sigma$ is the image of $x\otimes 1 \in \realdr_{\Q_p}(M)\tensor_{\Q_p}\Bdr$ under the morphism
  \begin{align}
    \label{eq:ComparisonAction}
    \realdr_{\Q_p}(M)\tensor_{\Q_p} \Bdr 
    &\underset{\sim}{\xrightarrow{\compd{p}}} \realp_{\Q_p}(M)\tensor_{\Q_p} \Bdr
    \underset{\sim}{\xrightarrow{\sigma\otimes\id_{\Bdr}}} \realp_{\Q_p}(M)\tensor_{\Q_p} \Bdr \xrightarrow{y\otimes\id_{\Bdr}} \Bdr.
  \end{align}
  Since $x \otimes 1$ is $G_{\Q_p}$-invariant and $\compd{p}$ is $G_{\Q_p}$-equivariant, $\compd{p}(x\otimes 1)$ is also $G_{\Q_p}$-invariant. We thus have
  \[\compd{p}(x\otimes 1) = \sum_{i} a_i \otimes b_i  = \sum_{i} \sigma^{-1}(a_i) \otimes \sigma^{-1}(b_i)\]
  for some $a_i \in \realp_{\Q_p}(M), b_i\in\Bdr$.
  Its image under the composite of the last two maps in \eqref{eq:ComparisonAction} is
  \begin{align*}
    &(y\otimes\id_{\Bdr})\circ(\sigma\otimes\id_{\Bdr})\left(\sum_{i} \sigma^{-1}(a_i) \otimes \sigma^{-1}(b_i)\right)
    =(y\otimes\id_{\Bdr})\left(\sum_{i} a_i \otimes \sigma^{-1}(b_i)\right)\\
    &\quad= \sum_{i} y(a_i)\sigma^{-1}(b_i)
    = \sigma^{-1}\left(\sum_{i} y(a_i)b_i\right) 
    = \sigma^{-1}\left(\int_{p} [M,x,y]\right).
  \end{align*}
  This proves the desired commutativity. 
\end{proof}

\begin{proposition}\label{prop:RelationWojtkowiakpHMZV}
  The following relation between the $p$-adic Ihara associator and the $p$-adic Hodge associator holds for each $\sigma \in G_\Q$:
  \begin{align*}
    \Phi_{\pH}(Y_0, Y_1)^{-1}\cdot \Phi^{\sigma(\dch^p)}_{\pH}(Y_0, Y_1)
    = \Phi^\sigma_{\pwoj}(tY_0, t\Phi_{\pH}(Y_0, Y_1)^{-1}Y_1\Phi_{\pH}(Y_0, Y_1)).
  \end{align*}
\end{proposition}
\begin{proof}
  We have the following commutative diagram.
  \[\begin{tikzcd}[ampersand replacement=\&]
    {\pipetoo(\Bdr)} \& {\Bdr\llangle X_0, X_1 \rrangle} \\
    {\pidroo(\Bdr)} \& {\Bdr\llangle Y_0, Y_1 \rrangle.}
    \arrow[hook, from=1-1, to=1-2]
    \arrow["\cong"', from=1-1, to=2-1]
    \arrow["c", from=1-2, to=2-2]
    \arrow[hook, from=2-1, to=2-2]
  \end{tikzcd}\]
  By tracing $(\dch^p)^{-1}\cdot\sigma(\dch^p)$ through the diagram, we obtain
  \begin{align*}
    \Phi_{\pH}(Y_0, Y_1)^{-1}\cdot \Phi^{\sigma(\dch^p)}_{\pH}(Y_0, Y_1) = \Phi^\sigma_{\pwoj}(c(X_0), c(X_1)).
  \end{align*}
  By \cref{par:NoncommutativeGeneratorImage}, the right-hand side is equal to
  \begin{align*}
    \Phi^\sigma_{\pwoj}(tY_0, t\Phi_{\pH}(Y_0, Y_1)^{-1}Y_1\Phi_{\pH}(Y_0, Y_1)).
  \end{align*}
\end{proof}

\begin{corollary}\label{cor:GaloisActionpHMZVDifference}
  Let $\indx{k}$ be an index.
  \begin{enumerate}
    \item For each $\sigma \in G_{\Q_p}$, $\sigma(\zeta_{\pH}(\indx{k})) - \zeta_\pH(\indx{k})$ belongs to $t\Bcr^+$.

    \item The image of $\zeta_{\pH}(\indx{k})$ under $\nu \colon \Bcr^+ \lra \breve{\Q}_p$ from \cref{par:BreveQpQuotient} lies in $\Q_p$.
  \end{enumerate}
\end{corollary}
\begin{proof}
  \begin{enumerate}
    \item Put $Y_1' = \Phi_{\pH}(Y_0, Y_1)^{-1}Y_1\Phi_{\pH}(Y_0, Y_1)$. Due to the equivariance \eqref{eq:GaloisActionOnpHMZV}, the formula of \cref{prop:RelationWojtkowiakpHMZV} can be rewritten as
    \begin{align}
      &\sigma(\Phi_\pH(Y_0,Y_1)) - \Phi_\pH(Y_0,Y_1) 
      = \Phi_\pH(Y_0,Y_1) (\Phi^\sigma_{\pwoj}(tY_0, tY'_1)-1).\label{eq:AssociatorsDifference}
    \end{align}
    Since the constant term of $\Phi_{\pH}$ is 1 and its coefficients belong to $\Bcr^+$ (\cref{prop:pHMZVBcrisplus}), the right-hand side belongs to $t\Bcr^+\llangle Y_0, Y_1\rrangle$. Thus, its coefficient $\sigma(\zeta_{\pH}(\indx{k})) - \zeta_\pH(\indx{k})$ belongs to $t\Bcr^+$.

    \item The Galois equivariance of $\nu$ and the fact that $t$ belongs to its kernel imply
    $\sigma(\nu(\zeta_\pH(\indx{k}))) = \nu(\zeta_\pH(\indx{k}))$.
    Therefore, $\nu(\zeta_\pH(\indx{k}))$ belongs to $\breve{\Q}_p^{G_{\Q_p}} = \Q_p$.
  \end{enumerate}
\end{proof}

\begin{example}\label{example:pHMZVComputation}
  Comparing coefficients in the identity of \cref{prop:RelationWojtkowiakpHMZV} gives explicit formulae relating Wojtkowiak's $p$-adic multiple zeta values and $p$-adic Hodge multiple zeta values. We set $\Delta^\sigma(\indx{k}) = \zeta^{\sigma(\dch^p)}_\pH(\indx{k}) - \zeta_\pH(\indx{k})$ for $\sigma \in G_{\Q}$ and an index $\indx{k}$. Note that when $\sigma$ belongs to $G_{\Q_p}$, $\Delta^\sigma(\indx{k})$ equals $\sigma(\zeta_\pH(\indx{k})) - \zeta_\pH(\indx{k})$.
  \begin{enumerate}
  \item In the depth-one case, we have
    \begin{align}
      \Delta^\sigma(k)
      =t^k \zeta^\sigma_\pwoj(k)=\begin{cases}
      \displaystyle \frac{t^k\kappa_k^{(p)}(\sigma)}{(1-p^{k-1})(k-1)!} & (\text{$k$ is odd}),\\
      \displaystyle \frac{t^kB_k (1-\chi_p(\sigma)^k)}{2\cdot k!} & (\text{$k$ is even}),
    \end{cases}\label{eq:WojDepthOne}
    \end{align}
    for $k \geq 2$ \cite[Examples 2.33]{furushotannakian}, where $\kappa_k^{(\ell)} \colon G_\Q \lra \Z_\ell$ denotes the $k$-th $\ell$-adic Soulé element for each odd integer $k \geq 3$ \cite[\S 6.2]{Iharabraids}. Here, $B_k$ denotes the Bernoulli number defined by $\displaystyle \frac{x}{e^x-1} = \sum_{n=0}^\infty B_n \frac{x^n}{n!}$.
    In particular, 
    \begin{align*}
      &\Delta^\sigma(2) = -t^2\frac{\chi_p(\sigma)^2-1}{24},\quad
      \Delta^\sigma(4) = t^4\frac{\chi_p(\sigma)^4-1}{1440}.
    \end{align*}
    Using the identity $\displaystyle \zeta_{\pH}(4) = \frac{2}{5}\zeta_\pH(2)^2$ \eqref{eq:EvenpHZetaValues}, we obtain
    \[0 = \Delta^{\sigma}(4) - \frac{2}{5}(\Delta^{\sigma}(2))^2 + \frac{t^2}{30}\Delta^{\sigma}(2) = \left(\frac{4}{5}\zeta_\pH(2) + \frac{t^2}{30}\right)\Delta^\sigma(2),\]
    from which it follows that
    \begin{align}
      \zeta_\pH(2) = -\frac{t^2}{24}, \quad \zeta_\pH(2k) = -\frac{t^{2k}B_{2k}}{2(2k)!}.\label{eq:pHMZVEvenExplicit}
    \end{align}
    Note that $t$ is the counterpart of $2\pi i$ in the $p$-adic Hodge-theoretic setting in that it is the period of $\Gm$. Therefore, this formula can be viewed as the  $p$-adic Hodge-theoretic analog of $\displaystyle \zeta(2) = -\frac{(2\pi i)^2}{24}$.

    \item In the depth-two case, one has
    \begin{align}
      t^{m+n}\zeta^\sigma_\pwoj(m,n)
      &= \Delta^\sigma(m,n) - \Delta^\sigma(n)\zeta_\pH(m)\label{eq:WojDepthTwo}\\
      &\quad- \sum_{j=0}^{m-1}(-1)^j\binom{n+j-1}{j}\zeta_\pH(n+j)\Delta^\sigma(m-j)\nonumber\\
      &\quad  - (-1)^m\sum_{k=1}^n\binom{m+n-k-1}{m-1}\Delta^\sigma(k)\zeta_\pH(m+n-k)\nonumber
    \end{align}
    for positive integers $m, n$ and $\sigma \in G_{\Q}$. 
    
    \item It is known that functional identities of Wojtkowiak's $\ell$-adic multiple polylogarithms acquire nontrivial ``error terms'' of lower weights. Some explicit examples are computed in \cite{NW11Tensor,NW20Distribution,NS25Landen,Shi23Spence,Shi26Landen}. We can compute those error terms explicitly by using the $p$-adic Hodge multiple zeta values. 
    
    For example, let us consider the depth-two stuffle identity. Assume that $m$ and $n$ are greater than 1. We replace Wojtkowiak's multiple zeta values in
    \[\zeta^\sigma_\pwoj(m,n) + \zeta^\sigma_\pwoj(n,m) + \zeta^\sigma_\pwoj(m+n) - \zeta^\sigma_\pwoj(m)\zeta^\sigma_\pwoj(n)\]
    by $p$-adic Hodge multiple zeta values using identities \eqref{eq:WojDepthOne} and \eqref{eq:WojDepthTwo}. Then, the terms with highest weight vanish due to the motivic relations of $p$-adic Hodge multiple zeta values. The remaining terms can be reorganized into a sum of  Wojtkowiak's values. Thus, we obtain the analog of the depth-two stuffle identity for Wojtkowiak's multiple zeta values
    \begin{align}
      &\zeta^\sigma_\pwoj(m,n) + \zeta^\sigma_\pwoj(n,m) + \zeta^\sigma_\pwoj(m+n) - \zeta^\sigma_\pwoj(m)\zeta^\sigma_\pwoj(n) \label{eq:StuffleWojtkowiak}\\
      &=\sum_{r=1}^{\left\lfloor\frac{m+n-1}{2}\right\rfloor}\left((-1)^{m}\binom{2r-1}{m-1}+(-1)^{n}\binom{2r-1}{n-1}\right)\frac{B_{2r}}{(2r)!}\zeta^\sigma_\pwoj(m+n-2r)\nonumber
    \end{align}
    for each $\sigma \in G_{\Q}$. Here, we set $\displaystyle \binom{m}{n} = 0$ for $m<n$. The right-hand side is the error terms.
    
    We expect to obtain further identities by defining $p$-adic Hodge multiple polylogarithms as in \cref{def:MotivicpHMZV} and comparing them with Wojtkowiak's multiple polylogarithms as in \cref{prop:RelationWojtkowiakpHMZV}.
  \end{enumerate}
\end{example}

\subsection{Relation to Furusho's and Deligne's $p$-adic multiple zeta values}\label{subsec:RelationtoFurushoDeligne}
Furusho \cite{furusho2004p} and Deligne \cite{Deligne2002AWS} defined variants of multiple zeta values in the $p$-adic numbers by using the Frobenius action on the rigid fundamental group. Our $p$-adic Hodge multiple zeta values give a lift of Furusho's $p$-adic multiple zeta values, and Deligne's $p$-adic multiple zeta values appear in the Frobenius action on $p$-adic Hodge multiple zeta values. See \cite{furushotannakian} for an in-depth treatment of these values.

\begin{numpar}\label{par:FurushopMZV}
  %Furusho's $p$-adic multiple zeta values are defined by Coleman integration in \cite{furusho2004p}, and a reformulation using Tannakian formalism and fundamental groups is given in \cite{furushotannakian}. Let us briefly review their definition. 
  There exists a canonical isomorphism
  \[\pidrs{i}{j} \tensor_{\Q} \Q_p \cong \pirigs{i}{j}\] 
  for $i,j \in \{0,1,2\}$. Note that 2 defines a $\Z_p$-valued point of $\tripod[\Z_p]$ with well-defined reduction, since $p$ is an odd prime.
  The rigid fundamental group carries a Frobenius automorphism $F_\rig$ induced by the absolute Frobenius on $\mathcal{X}_{\F_p}$. We use the same symbol for the Frobenius automorphism on the de Rham side transported by the isomorphism above. The $p$-adic Hodge-theoretic comparison in \cref{par:ComparisonMTNumberField} induces an isomorphism 
  \[\pidrs{i}{j} \tensor_{\Q} \Q_p\cong \dieu_\cris(\pipets{i}{j}).\] 
  Hence, $\pidrs{i}{j} \tensor_{\Q} \Q_p$ is also equipped with the Frobenius induced by $\dieu_\cris$, which is denoted by $F_\cris$. These two automorphisms agree by virtue of \cref{lem:TwoFrobeniiAgree} below, so we let $F$ denote this map.

  There exists a unique Frobenius-invariant path $c_{\tangzero,\tangone} \in \pidroi(\Q_p)$ \cite[Corollary 3.2]{bessercoleman}, \cite[Theorem 4.1]{besserfurusho}, that is, $F_{\rig}(c_{\tangzero,\tangone}) = c_{\tangzero,\tangone}$. We define the \emph{$p$-adic Drinfeld associator} $\Phi_\pF(Y_0, Y_1)$ to be the image of $c_{\tangzero,\tangone}$ under the embedding
  \[\pidroi(\Q_p) \overset{j}{\hookrightarrow} \Q_p\llangle Y_0, Y_1\rrangle.\]
  For an index $\indx{k} =(k_1,\dots,k_m)$, we define \emph{Furusho's $p$-adic multiple zeta value} $\zeta_\pF(\indx{k})$ by
  \[\zeta_\pF(\indx{k}) =(-1)^m\coeff(\Phi_\pF(Y_0, Y_1), Y_0^{k_m-1}Y_1 \cdots Y_0^{k_1-1}Y_1) \in \Q_p.\]

  Deligne's $p$-adic multiple zeta values are defined using the Frobenius action on the canonical de Rham path. We define the \emph{$p$-adic Deligne associator} $\Phi_\pD(Y_0, Y_1)$ to be the image of $d_{\tangone, \tangzero} \cdot F_\rig^{-1}(d_{\tangzero, \tangone})$ under the embedding
  \[\pidroo(\Q_p) \overset{j}{\hookrightarrow} \Q_p\llangle Y_0, Y_1\rrangle.\]
  Following \cite[Definition 1.7]{furushotannakian} and \cite[13.6]{deligneminusthreepoints}, we use the inverse of the Frobenius here. For an index $\indx{k}=(k_1,\dots,k_m)$, we define \emph{Deligne's $p$-adic multiple zeta value} $\zeta_\pD(\indx{k})$ by
  \[\zeta_\pD(\indx{k}) =(-1)^m\coeff(\Phi_\pD(Y_0, Y_1), Y_0^{k_m-1}Y_1 \cdots Y_0^{k_1-1}Y_1) \in \Q_p.\]

  It is known that 
  \begin{align}
    \coeff(\Phi_\pD, Y_i) = \coeff(\Phi_\pF, Y_i)=0 \label{eq:FurushoDeligneLinearZero}
  \end{align}
  for $i=0,1$ \cite[Note 2.6, Theorem 2.8]{furushotannakian}.
\end{numpar}

\begin{lemma}\label{lem:TwoFrobeniiAgree}
  Let $i,j \in \{0,1\}$. The two Frobenius automorphisms $F_\rig$ and $F_\cris$ on $\pidrs{i}{j} \tensor_{\Q}\Q_p$ introduced in \cref{par:FurushopMZV} agree.
\end{lemma}
\begin{proof}
  Put $X = \tripod[\Q_p]$, $H^{\dR} = \hdrs22 \tensor_{\Q} \Q_p$, and $H^{p\text{-}\et} = \hpets22$. We first show that $F_\rig$ and $F_\cris$ agree on $H^{\dR}$.
  Olsson's comparison isomorphism \cite[Theorem 1.8, \S 4.27]{Olsson2011} gives a Galois- and Frobenius-equivariant isomorphism
  \[\alpha \colon H^{\dR} \cong \dieu_{\cris}(H^{p\text{-}\et}),\]
  where the Frobenius on the left-hand side is $F_\rig$. We also have Déglise--Nizioł's comparison \cite[\S 4.15]{degniz} introduced in \cref{par:ComparisonMTNumberField}
  \[\compd{p} \colon H^{\dR}  \cong \dieu_\cris(H^{p\text{-}\et}).\]
  Since $F_{\cris}$ is the automorphism induced by the latter isomorphism, it suffices to show that $\alpha$ and $\compd{p}$ are equal. Both $\alpha$ and $\compd{p}$ are isomorphisms of Hopf algebras and respect Hodge filtrations \cite[Corollary 8.13]{olsson2016bar}, \cite[\S 4.15]{degniz}.

  The two isomorphisms induce isomorphisms of Hopf algebras
  \[H^{\dR} \tensor_{\Q_p} \Bcr \cong H^{p\text{-}\et} \tensor_{\Q_p} \Bcr.\]
  The primitive subspaces of the two Hopf algebras identify with the respective cohomology groups
  \[\Prim(H^{\dR}) \cong \homol_{\dR}^1(X/\Q_p),\quad \Prim(H^{p\text{-}\et}) \cong \homol_{\et}^1(X_{\overline{\Q_p}}, \Q_p),\]
  and thus the morphisms $\alpha$ and $\compd{p}$ induce
  \[\alpha', \compd{p}' \colon \Prim(H^{\dR})\tensor_{\Q_p}\Bcr \cong \Prim(H^{p\text{-}\et})\tensor_{\Q_p}\Bcr\]
  on these subspaces. Here, $\alpha'$ is identified with Faltings' comparison of the de Rham and the $p$-adic étale cohomology of $\tripod[\Q_p]$ by \cite[\S 8.12]{olsson2016bar} and \cite[\S 6.17]{Olsson2011}, and $\compd{p}'$ is identified with Beilinson's comparison \cite[Lemma 2.22, \S 4.15]{degniz}. Since $(X, \projsp^1_{\Z_p})$ is a semi-stable pair split over $\Z_p$ in the sense of \cite[\S 4.3.3]{niziol2020uniqueness}, \cite[\S 2.3]{nekovarniziol}, these two maps are identical thanks to \cite[Theorem 4.36 (2)]{niziol2020uniqueness}. Therefore, the automorphism $u := \alpha^{-1}\circ\compd{p}$ of $H^{\dR}$ is the identity on the primitive part. Under the isomorphism $H^{\dR} \cong \Q_p\langle y_0, y_1 \rangle_\shuffle$, the primitive part is identified with the subspace spanned by $y_0$ and $y_1$. Let us prove that $u$ fixes all words by induction on the length. Suppose that $u$ fixes all words of length less than $n$ for some $n\geq 2$. Then, for a word $w$ of length $n$, one can show that $u(w)-w$ is a primitive element. Since $u$ respects the Hodge filtration, $u(w) - w \in \Prim(H^{\dR}) \cap F^nH^{\dR} =0$. Thus, $u$ is the identity on all of $H^{\dR}$. This proves $F_\rig = F_\cris$ on $H^{\dR}$.

  We now consider the case of tangential base points. For $i=0,1$, set $d_i = d_{2, b_i} \in \pidrs{2}{i}(\Q)$ and let $Y'_i \in \pedrs{i}{i}$ be the generator coming from the local monodromy of \cref{par:LocalMonodromy}. Since the Frobenius acts on $\dieu_\cris(\Q_p(-1))$ by $p$, $F_\cris$ sends $Y'_i$ to $pY'_i$. By the proof of \cite[Lemma 2.9]{furushotannakian}, $F_\rig$ also sends $Y'_i$ to $pY'_i$. Applying $F_\rig^{-1} = F_\cris^{-1}$ to $d_i^{-1} Y'_i d_i \in \pedrs{2}{2}$ and cancelling $1/p$, we obtain
  \[F^{-1}_\rig(d_i)^{-1} Y'_i F^{-1}_\rig(d_i) = F^{-1}_\cris(d_i)^{-1} Y'_i F^{-1}_\cris(d_i),\]
  that is, $F^{-1}_\rig(d_i)F^{-1}_\cris(d_i)^{-1}$ centralizes $Y'_i$. Since the centralizer of $Y'_i$ is $\Q_p Y'_i$ by \cite[Lemme 4.7]{delgon}, there exist scalars $a_0, a_1 \in \Q_p$ such that
  \begin{align}
    F^{-1}_\rig(d_i) = \exp(a_iY'_i) F^{-1}_\cris(d_i). \label{eq:EigCrysDifference}
  \end{align}
  
  Let $d$ be the path $d_1d_0^{-1} = d_{\tangzero,\tangone} \in \pidrs01 (\Q_p)$. We claim that the images of $F^{-1}_\rig(d)$ and $F^{-1}_\cris(d)$ under the embedding $\pidrs01 (\Q_p) \lra \Q_p\llangle Y_0, Y_1\rrangle$ have zero linear terms. For $F^{-1}_\rig(d)$, the image is precisely the Deligne associator, so the claim follows from \eqref{eq:FurushoDeligneLinearZero}. For $F^{-1}_\cris(d)$, consider the exact sequence in $\MT(\Z)$
  \[0 \lra \Q(0) \lra W_2(\hmots01) \lra \Q(-1)^{\oplus 2} \lra 0.\]
  It uniquely splits because $\Ext^1_{\MT(\Z)}(\Q(0), \Q(1))=0$ and $\Hom_{\MT(\Z)}(\Q(0), \Q(1))=0$. Recall that under the isomorphism $\hdrs01 \cong \Q\langle y_0, y_1\rangle_\shuffle$, the subspace $W_2(\hdrs01)$ is spanned by $1$, $y_0$, $y_1$, and the span of $y_0$, $y_1$ corresponds to the de Rham realization of the direct summand $\Q(-1)^{\oplus 2}$. Therefore, $(F^{-1}_\cris)^*$ acts on $y_i$ by $1/p$. Since the image of $d$ under the embedding is $1$, we have $d(y_0) = d(y_1)=0$ when $d$ is regarded as an element of ${\hdrs01}^\vee$. Therefore, we have
  \[(F_\cris^{-1}(d))(y_i) = d((F_\cris^{-1})^* (y_i)) = p^{-1}d(y_i) = 0,\]
  that is, the coefficients of $Y_0$ and $Y_1$ in $F^{-1}_\cris(d)$ are both zero.

  From \eqref{eq:EigCrysDifference}, one obtains
  \[F^{-1}_\rig(d) = \exp(a_1 Y'_1) F^{-1}_\cris(d) \exp(-a_0 Y'_0) \quad \text{in $\pidrs01 (\Q_p)$}.\]
  Considering its image under the embedding $\pidrs01 (\Q_p) \lra \Q_p\llangle Y_0, Y_1\rrangle$ and comparing the linear terms, we get $a_1Y_1 - a_0Y_0 = 0$, and thus $a_0=a_1=0$. Hence, we have $F^{-1}_\rig(d_i) = F^{-1}_\cris(d_i)$. For each $\Q_p$-algebra $R$ and $g \in \pidrs{i}{j} (R)$ with $i,j \in \{0,1\}$, the path $d_j^{-1} g d_i$ belongs to $\pidrs22 (R)$. Thus, we have
  $F^{-1}_\rig(d_j^{-1} g d_i) = F^{-1}_\cris(d_j^{-1} g d_i)$
  because $F^{-1}_\rig$ and $F^{-1}_\cris$ agree on $\pidrs22$. Furthermore, $F^{-1}_\rig(d_i) = F^{-1}_\cris(d_i)$ implies $F^{-1}_\rig(g) = F^{-1}_\cris(g)$. Therefore, we have $F_\rig = F_\cris$ on $\pidrs{i}{j}\tensor_\Q \Q_p$.
\end{proof}

\begin{theorem}\label{thm:pHMZVReducesToFurushopMZV}
  Let $\nu \colon \Bcr^+ \lra \breve{\Q}_p$ be the morphism defined in \cref{par:BreveQpQuotient}. Then, we have
  $\nu(\zeta_\pH(\indx{k})) = \zeta_{\pF}(\indx{k})$
  for each index $\indx{k}$.
\end{theorem}
\begin{proof}
  The $p$-adic Hodge associator $\Phi_\pH$ corresponds to the $\Bcr$-valued point
  \[\Phi_\pH \colon \hdroi\tensor_{\Q}\Q_p \lra \hdroi \tensor_{\Q}\Bcr \cong \hpetoi\tensor_{\Q_p}\Bcr \xrightarrow{\dch^p\otimes \id_{\Bcr}} \Bcr.\]
  By \cref{lem:MixedTateCrystallineRepBcrisplus}, this morphism factors through $\Bcr^+ \subseteq \Bcr$. Moreover, the composite
  \[\nu(\Phi_\pH) \colon \hdroi\tensor_{\Q}\Q_p \xrightarrow{\Phi_\pH} \Bcr^+ \overset{\nu}{\lra} \breve{\Q}_p\]
  factors through $\Q_p \subseteq \breve{\Q}_p$ by \cref{cor:GaloisActionpHMZVDifference}. These morphisms fit into the following commutative diagram.
  \[
  \begin{tikzcd}[ampersand replacement=\&]
    {\displaystyle\hdroi\tensor_{\Q}\Q_p} \& {\displaystyle\hdroi\tensor_{\Q}\Q_p} \\
    {\displaystyle\hdroi\tensor_{\Q}\Bcr} \& {\displaystyle\hdroi\tensor_{\Q}\Bcr} \\
    {\displaystyle\hpetoi\tensor_{\Q_p}\Bcr} \& {\displaystyle\hpetoi\tensor_{\Q_p}\Bcr} \\
    \Bcr \& \Bcr \\
    {\Bcr^+} \& {\Bcr^+} \\
    {\breve{\Q}_p} \& {\breve{\Q}_p} \\
    {\Q_p} \& {\Q_p.}
    \arrow["{\phi=\id}", from=7-1, to=7-2]
    \arrow[hook, from=7-1, to=6-1]
    \arrow[hook, from=7-2, to=6-2]
    \arrow["\phi", from=6-1, to=6-2]
    \arrow["\nu"', from=5-1, to=6-1]
    \arrow["\phi", from=5-1, to=5-2]
    \arrow[hook, from=5-1, to=4-1]
    \arrow["\nu", from=5-2, to=6-2]
    \arrow[hook, from=5-2, to=4-2]
    \arrow["\phi", from=4-1, to=4-2]
    \arrow["{\dch^p\otimes\id}"', from=3-1, to=4-1]
    \arrow["{\id\otimes\phi}", from=3-1, to=3-2]
    \arrow["{\dch^p\otimes\id}", from=3-2, to=4-2]
    \arrow["{\compd{p}}"', "{\cong}", from=2-1, to=3-1]
    \arrow["{F^*\otimes\phi}", from=2-1, to=2-2]
    \arrow["{\compd{p}}", "{\cong}"', from=2-2, to=3-2]
    \arrow["{\nu(\Phi_{\pH})}"', bend right=70, from=1-1, to=7-1]
    \arrow["{\Phi_\pH}"', bend right=50, from=1-1, to=5-1]
    \arrow[hook, from=1-1, to=2-1]
    \arrow["{F^*}", from=1-1, to=1-2]
    \arrow["{\nu(\Phi_{\pH})}", bend left=70, from=1-2, to=7-2]
    \arrow["{\Phi_\pH}", bend left=50, from=1-2, to=5-2]
    \arrow[hook, from=1-2, to=2-2]
  \end{tikzcd}
  \]
  Commutativity of the diagram yields $\nu(\Phi_\pH) \circ F^* =\nu(\Phi_\pH)$, and the uniqueness of the Frobenius-invariant path implies that $\nu(\Phi_\pH)$ coincides with $c_{\tangzero, \tangone}$. This proves
  $\nu(\Phi_\pH) = \Phi_{\pF}$.
\end{proof}

\begin{corollary}\label{cor:FurushopMZVUpperBound}
  Let $\zetaalg_\pF$ be the $\Q$-vector subspace of $\Q_p$ spanned by $\zeta_\pF(\indx{k})$ for all indices $\indx{k}$, and let $\zetaalg_{\pF,n}$ be the subspace spanned by the values $\zeta_{\pF}(k_1,\dots,k_m)$ with $k_1+\cdots + k_m=n$.
  \begin{enumerate}
    \item Furusho's $p$-adic multiple zeta values satisfy motivic relations, and $\zeta_\pF(2k) = 0$ for positive integers $k$.
    \item Define the sequence $d'_n$ by
  \begin{align*}
      d'_0 = 1,\quad
      d'_1 = d'_2 = 0,\quad
      d'_k = d'_{k-2} + d'_{k-3} \quad (k \geq 3).
    \end{align*}
    Then, we have $\dim_{\Q} \zetaalg_{\pF,n} \leq d'_n$.
  \end{enumerate}
\end{corollary}
\begin{proof}
  There exists a morphism of $\Q$-algebras
  \[\zetamot \lra \zetamotph \overset{\int_p}{\lra} \zetaalg_{\pH} \overset{\nu}{\lra} \Q_p,\quad \zeta^\mot(\indx{k}) \longmapsto \zeta_{\pF}(\indx{k}).\]
  It annihilates $\zeta^\mot(2)$ because Fontaine's $t$ belongs to the kernel of $\nu$ and $\zeta_{\pH}(2) = -t^2/24$ \eqref{eq:pHMZVEvenExplicit}. Hence, it induces a surjection $\zetamot/(\zeta^\mot(2)) \lra \zetaalg_\pF$, which completes the proof.
\end{proof}

\begin{remark}
  These results are not new. Furusho \cite[Note 3.10 (3)]{furushotannakian} proved the motivic relations, and Yamashita \cite[Theorem 1.3]{Yamashita2010} proved the upper bound on the dimension. Our argument gives an alternative proof of both results.
\end{remark}

\begin{proposition}\label{prop:DelignepMZVAndpHMZV}
  Let $\Phi_\pH^\phi(Y_0, Y_1)$ be the noncommutative formal power series obtained by applying $\phi$ to each coefficient of $\Phi_\pH(Y_0, Y_1)$. Then, the following formula holds.
  \[\Phi_\pH(Y_0, Y_1) = \Phi_\pD(Y_0, Y_1)\Phi^\phi_\pH\left(\frac{Y_0}{p}, \Phi_\pD(Y_0, Y_1)^{-1}\frac{Y_1}{p}\Phi_\pD(Y_0, Y_1)\right).\]
\end{proposition}
\begin{proof}
  As explained in the proof of \cite[Lemma 2.9]{furushotannakian}, the automorphism of $\Q_p\llangle Y_0, Y_1\rrangle$ induced by the action of $F^{-1}$ on $\pidroo$ is given by
  \begin{align}
    F^{-1}(Y_0) = \frac{Y_0}{p},\quad F^{-1}(Y_1) = \Phi_\pD(Y_0, Y_1)^{-1}\frac{Y_1}{p}\Phi_\pD(Y_0, Y_1).\label{eq:FrobeniusActionExplicit}
  \end{align}

  We have the commutative diagram
  \[\begin{tikzcd}[ampersand replacement=\&]
    {\displaystyle\hdroi\tensor_{\Q}\Q_p} \& {\displaystyle\hdroi\tensor_{\Q}\Q_p} \\
    {\displaystyle\hdroi\tensor_{\Q}\Bcr} \& {\displaystyle\hdroi\tensor_{\Q}\Bcr} \\
    {\displaystyle\hpetoi\tensor_{\Q_p}\Bcr} \& {\displaystyle\hpetoi\tensor_{\Q_p}\Bcr} \\
    \Bcr \& \Bcr,
    \arrow[hook, from=1-1, to=2-1]
    \arrow["{\Phi_{\pH}}"', bend right=60, from=1-1, to=4-1]
    \arrow["{(F^{-1})^*}"', from=1-2, to=1-1]
    \arrow[hook, from=1-2, to=2-2]
    \arrow["{\Phi_{\pH}}", bend left=60, from=1-2, to=4-2]
    \arrow["{F^*\otimes\phi}", from=2-1, to=2-2]
    \arrow["\cong"', from=2-1, to=3-1]
    \arrow["\cong", from=2-2, to=3-2]
    \arrow["{\id\otimes\phi}", from=3-1, to=3-2]
    \arrow["{\dch^p}"', from=3-1, to=4-1]
    \arrow["{\dch^p}", from=3-2, to=4-2]
    \arrow["{\phi}"', from=4-1, to=4-2]
  \end{tikzcd}\]
  from which it follows that the image of $\Phi^\phi_{\pH} \in \pidroi(\Bcr)$ under $F^{-1} \colon \pidroi(\Bcr) \lra \pidroi(\Bcr)$ is $\Phi_{\pH}$. Under the embedding into $\Bcr\llangle Y_0, Y_1 \rrangle$, this image corresponds to
  \begin{align}
    j(d_{\tangone,\tangzero}\cdot F^{-1}(\Phi_\pH^{\phi})) 
    = j(d_{\tangone,\tangzero}\cdot F^{-1}(d_{\tangzero,\tangone})) \cdot j(F^{-1}(d_{\tangone,\tangzero} \cdot\Phi_\pH^{\phi})). \label{eq:PhiphiImage}
  \end{align}
  The first factor is the Deligne associator. In the second factor, the Frobenius action is the one on $\pidroo$, so it is described by the formula \eqref{eq:FrobeniusActionExplicit}. Thus, \eqref{eq:PhiphiImage} is equal to
  \[\Phi_\pD(Y_0, Y_1)\Phi^\phi_\pH\left(\frac{Y_0}{p}, \Phi_\pD(Y_0, Y_1)^{-1}\frac{Y_1}{p}\Phi_\pD(Y_0, Y_1)\right).\]
  This proves the desired identity.
\end{proof}

\begin{remark}\label{rem:DelignepMZVpHMZVRelation}
  \begin{enumerate}
    \item Applying $\nu \colon \Bcr^+ \lra \breve{\Q}_p$ to the identity in \cref{prop:DelignepMZVAndpHMZV}, we obtain
      \[\Phi_\pF(Y_0, Y_1) = \Phi_\pD(Y_0, Y_1)\Phi_\pF\left(\frac{Y_0}{p}, \Phi_\pD(Y_0, Y_1)^{-1}\frac{Y_1}{p}\Phi_\pD(Y_0, Y_1)\right),\]
    which is the formula proven by Furusho \cite[Theorem 2.8]{furushotannakian}.

    \item We can interpret \cref{prop:DelignepMZVAndpHMZV} as a description of the Frobenius action on $p$-adic Hodge multiple zeta values. For example, in the depth-one case, we have
    \[\zeta_\pD(k) = \zeta_\pH(k) - \frac{1}{p^k}\phi(\zeta_\pH(k))\]
    for $k\geq 2$.
  \end{enumerate}
\end{remark}

\subsection{Algebraic independence}\label{subsec:AlgebraicIndependence}
We show that the corresponding version of Grothendieck's period conjecture for $p$-adic Hodge-theoretic periods of mixed Tate motives over $\Z$ is equivalent to the conditions of \cref{cor:SchneiderAndFaithfulFlatness}. This can be done via the equivalence criterion for mixed Tate categories of \cref{prop:MTCatEquivalenctCriterion}.

\begin{numpar}\label{par:GaloisGroupToMotivicGaloisGroup}
  Let $p$ be an odd prime. Let $\Psi'_p \colon G_{\Q_p} \lra \motgalp{\Z}(\Q_p)$ be the composite
  \[\begin{tikzcd}[ampersand replacement=\&]
    {G_{\Q_p}} \& {\mtgcris_{\Q_p}(\Q_p)} \& {\mtgcris_{\Z[1/p]}(\Q_p)} \& {\motgalp{\Z}(\Q_p).}
    \arrow["{\Psi_{\Q_p}}","{\text{\ref{lem:GlobalCompletionZariskiDensity}}}"', from=1-1, to=1-2]
    \arrow["{\loc^p}", from=1-2, to=1-3]
    \arrow["{\cong}","{\text{\ref{prop:EtaleMotGalIsIsomorphicToMTCompletion}}}"', from=1-3, to=1-4]
  \end{tikzcd}\]
\end{numpar}

\begin{lemma}\label{lem:NonVanishingZariskiDensity}
  Fix an odd prime $p$. The image of $\Psi'_p$ is Zariski-dense if and only if the equivalent conditions of \cref{cor:SchneiderAndFaithfulFlatness} are satisfied.
\end{lemma}
\begin{proof}
  By \cref{lem:GlobalCompletionZariskiDensity}, $\Psi_{\Q_p}$ has a Zariski-dense image. Thus, $\Psi'_p$ has a Zariski-dense image if and only if the localization $\mtgcris_{\Q_p} \lra \mtgcris_{\Z[1/p]}$ is faithfully flat. This is (4) of \cref{cor:SchneiderAndFaithfulFlatness}.
\end{proof}

\begin{theorem}\label{thm:GrothendieckPeriodConjectureForpAdicHodgePeriods}
  Fix an odd prime $p$. The realization morphism
  \[\int_{p} \colon \Pmotph(\Z) \lra \Bdr\]
  is injective if and only if the equivalent conditions of \cref{cor:SchneiderAndFaithfulFlatness} are satisfied.
\end{theorem}
\begin{proof}
  Set $T = \Isomts_{\MT(\Z)_{\Q_p}}(\realdr_{\Q_p}, \realp_{\Q_p})$. Since $T$ is integral by \cref{lemma:MTCatIsomTorsorGeomInteg} and $\Bdr$ is a field, the injectivity of the realization morphism is equivalent to saying that the image of 
  $\compd{p} \colon \Spec\Bdr \lra T$
  is the generic point. 

  Assume that the conditions of \cref{cor:SchneiderAndFaithfulFlatness} are satisfied. Then, \cref{lem:NonVanishingZariskiDensity} implies that $\Psi'_p$ has a Zariski-dense image. Let $\eta \in T$ be the image of $\compd{p}$. By the compatibility of \cref{lemma:Equivariance}, the automorphism of $T$ induced by the action of $\Psi'_p(\sigma)$ fixes $\eta$ for every $\sigma \in G_{\Q_p}$. Applying \cref{lem:fixedpointgeneric} below to $G = \motgalp{\Z}$, $x=\eta$, and $H = \{\Psi'_p(\sigma) \mid \sigma \in G_{\Q_p}\}$, we conclude that $\eta$ is the generic point of $T$.

  Conversely, suppose that the localization map
  \[\Ext^1_{\mtRep^{\cris}_{\Q_p}(G_{\Z[1/p]})}(\Q_p(0), \Q_p(n)) \lra \Ext^1_{\mtRep^{\cris}_{\Q_p}(G_{\Q_p})}(\Q_p(0), \Q_p(n))\]
  is not injective for some $n>0$. A nonzero element of the kernel of this map gives, under the identification $\Ext^1(\Q_p(0), \Q_p(n)) \cong \Ext^1(\Q_p(-n), \Q_p(0))$, a two-dimensional crystalline $p$-adic representation of $G_{\Z[1/p]}$ fitting into the short exact sequence
  \begin{align*}
    0 \lra \Q_p(0) \lra E \lra \Q_p(-n) \lra 0, 
  \end{align*}
  which is nonsplit as a representation of $G_{\Z[1/p]}$, but splits upon restriction to $G_{\Q_p}$. Choose a basis $e_0, e_n$ of $E$ adapted to the splitting, that is, the action of each $\sigma \in G_{\Q_p}$ is given by
  \[\sigma(e_0) = e_0,\quad \sigma(e_n) = \chi_p(\sigma)^{-n} e_n.\]
  For each $\tau \in G_{\Z[1/p]}$, we write the action as
  \begin{align}
    \tau(e_0) = e_0,\quad \tau(e_n) = c(\tau)e_0 + \chi_p(\tau)^{-n}e_n, \label{eq:GlobalAction}
  \end{align}
  where $c$ is a map $G_{\Z[1/p]} \lra \Q_p$ identically zero on $G_{\Q_p}$ but does not vanish identically on $G_{\Z[1/p]}$. 

  Through the equivalence $\mtRep^{\cris}_{\Q_p}(G_{\Z[1/p]}) \simeq \MT(\Z)_{\Q_p}$, we regard $E$ as an object of the latter category. Its $p$-adic étale realization $\realp_{\Q_p}(E)$ is the underlying vector space, and the de Rham realization $ \realdr_{\Q_p}(E)$ is identified with
  \begin{align*}
    \dieu_{\dR}(E) = (E \tensor_{\Q_p}\Bdr)^{G_{\Q_p}} = (e_0\otimes 1)\Q_p \oplus (e_n \otimes t^{n})\Q_p.
  \end{align*}
  Let $e'_0 = e_0\otimes 1$, $e'_n = e_n\otimes t^{n}$ be the basis of $\dieu_{\dR}(E)$, and let $e_0^\vee$, $e_n^\vee$ be the corresponding dual basis in $\realp_{\Q_p}(E)^\vee$. Then, $E \in \MT(\Z)_{\Q_p}$, $e'_n \in \realdr_{\Q_p}(E)$, and $e_0^\vee \in \realp_{\Q_p}(E)^\vee$ define an element $e= [E, e'_n, e_0^\vee]$ of $\Pmotph(\Z)$. From \eqref{eq:GlobalAction}, the action of each $\tau \in G_{\Z[1/p]}$ on $e$ through $G_{\Z[1/p]} \lra \motgalp{\Z}(\Q_p)$ is given by
  \[e^\tau = [E, e'_n, e_0^\vee\circ\tau] = [E, e'_n, e_0^\vee] + c(\tau)[E, e'_n, e_n^\vee].\]
  Thus, its realization is
  \begin{align*}
    \int_{p} e^\tau &= \int_{p} [E, e'_n, e_0^\vee] + c(\tau)\int_{p}[E, e'_n, e_n^\vee]
    = e_0^\vee(\compd{p}(e'_n)) + c(\tau)e_n^\vee(\compd{p}(e'_n))\\
    &= e_0^\vee(e_n\otimes t^{n}) + c(\tau)e_n^\vee(e_n\otimes t^{n})
    = c(\tau)t^{n},
  \end{align*}
  where $\compd{p} \colon \realdr_{\Q_p}(E) \tensor_{\Q_p} \Bdr \cong \realp_{\Q_p}(E) \tensor_{\Q_p} \Bdr$ denotes the comparison isomorphism. In particular, since $c$ is zero on $G_{\Q_p}$, taking $\tau = \id$ gives $\displaystyle \int_{p}e = 0$. However, since $c$ is not identically zero, one can choose $\tau \in G_{\Z[1/p]}$ satisfying $c(\tau) \neq 0$. For such $\tau$, the realization of $e^\tau$ is nonzero\footnote{This does not contradict \cref{lemma:Equivariance}, since this lemma only establishes $G_{\Q_p}$-equivariance, not $G_{\Z[1/p]}$-equivariance.}. Hence, $e$ is nonzero in $\Pmotph(\Z)$. This shows that the realization morphism is not injective.
\end{proof}

\begin{lemma}\label{lem:fixedpointgeneric}
  Let $k$ be a field of characteristic zero, $G = \Spec A$ be a reduced affine group scheme over $k$, and $X = \Spec R$ be a left $G$-torsor over $k$. Suppose that a Zariski-dense subset $H \subseteq G(k)$ and a (not necessarily closed) point $x \in X$ are given. If, for each $\sigma \in H$, the morphism
  \begin{align*}
    X = \Spec k \fibprod_k X \xrightarrow{\sigma \times \id_X} G \fibprod_k X \xrightarrow{\mathrm{action}} X
  \end{align*}
  fixes $x$, then we have $\overline{\{x\}} = X$.
\end{lemma}
\begin{proof}
  It suffices to show that $V := \overline{\{x\}}$ is stable under the $G$-action, that is, the restriction of the action morphism $G\fibprod_k V \lra X$ factors through $V \subseteq X$. In fact, if this is the case, take a point $\alpha \in V(K)$ over some (possibly transcendental) field extension $K/k$. Then it induces an isomorphism $G_K \cong X_K;\ g \mapsto g\cdot\alpha$. By the $G$-stability of $V$, this factors through the closed subscheme $V_K \subseteq X_K$, which forces $V_K=X_K$, and thus $V=X$.
  
  Let $c \colon R \lra A \tensor_k R$ be the $A$-coaction on $R$, and let $\mathfrak{q} \subseteq R$ be the prime ideal corresponding to $x \in X$. Then, $V$ is $G$-stable if and only if the map
  \[R \overset{c}{\lra} A \tensor_{k} R \lra A \tensor_k (R/\mathfrak{q})\]
  factors through the quotient $R \lra R/\mathfrak{q}$.

  For each $\sigma \in H$, write $\mathfrak{p}_\sigma \subset A$ for the corresponding maximal ideal. Since $A$ is reduced, the Zariski density of $H$ means $\displaystyle \bigcap_{\sigma \in H} \mathfrak{p}_\sigma = \sqrt{0} = 0$.
  Hence, the map
  \begin{align*}
    \phi \colon A \lra \prod_{\sigma \in H} A/\mathfrak{p}_\sigma \cong k^H
  \end{align*}
  is injective, where $k^H$ denotes the product of copies of $k$ indexed by $H$. 

  Since $k$ is a field, any base change of $\phi$ remains injective, and the canonical map $k^H \tensor_k M \lra M^H$ is also injective for any $k$-vector space $M$. We can organize these morphisms into the following commutative diagram with injections designated by tailed arrows.
  \[\begin{tikzcd}[ampersand replacement=\&]
    R \& {A\tensor_{k}R} \& {k^H\tensor_{k}R} \& {R^H} \& R \\
    {R/\mathfrak{q}} \& {A\tensor_{k}(R/\mathfrak{q})} \& {k^H\tensor_{k}(R/\mathfrak{q})} \& {(R/\mathfrak{q})^H} \& {R/\mathfrak{q}.}
    \arrow["c", from=1-1, to=1-2]
    \arrow[two heads, from=1-1, to=2-1]
    \arrow["{\phi\tensor_k R}", tail, from=1-2, to=1-3]
    \arrow["\psi", bend left=30, tail, from=1-2, to=1-4]
    \arrow[two heads, from=1-2, to=2-2]
    \arrow[tail, from=1-3, to=1-4]
    \arrow[two heads, from=1-3, to=2-3]
    \arrow["{\mathrm{pr}_\sigma}", from=1-4, to=1-5]
    \arrow[two heads, from=1-4, to=2-4]
    \arrow[two heads, from=1-5, to=2-5]
    %\arrow[dashed, from=2-1, to=2-2]
    \arrow["{\phi\tensor_k (R/\mathfrak{q})}"', tail, from=2-2, to=2-3]
    \arrow["{\psi'}"', bend right = 30, tail, from=2-2, to=2-4]
    \arrow[tail, from=2-3, to=2-4]
    \arrow["{\mathrm{pr}_\sigma}"', from=2-4, to=2-5]
  \end{tikzcd}\]
  The condition that $\sigma \in H$ fixes $x$ implies that the composite along the top row preserves $\mathfrak{q}$. Therefore, if $f \in \mathfrak{q}$, it vanishes in $R/\mathfrak{q}$ in the lower right corner for every $\sigma \in H$. Thus, its image in $(R/\mathfrak{q})^H$ is also zero, so the injectivity of $\psi'$ implies that it is zero in $A\tensor_{k}(R/\mathfrak{q})$, which means that $R \overset{c}{\lra} A \tensor_{k} R \lra A \tensor_k (R/\mathfrak{q})$ factors through $R/\mathfrak{q}$.
\end{proof}

\begin{corollary}\label{cor:ZagierDimensionConjectureOddRegular}
  Let $p$ be an odd regular prime.
  \begin{enumerate}
    \item The realization morphism is injective. In particular, it induces an isomorphism
    $\zetamotph \cong \zetaalg_{\pH}$.
    \item As a $\Q_p$-algebra, $\zetaalg_\pH$ of $p$-adic Hodge multiple zeta values is freely generated by the values $\zeta_\pH(\indx{k})$ with $\indx{k}$ indexed by Lyndon words on $\{3 \prec 2\}$.
    \item We have
    \[\zetaalg_\pH = \bigoplus_{n \geq 0} \zetaalg_{\pH, n}\]
    and
    $\dim_{\Q_p} \zetaalg_{\pH,n} = d_n$,
    where $d_n$ is the sequence determined by 
    \begin{align*}
      d_0 = 1,\quad
      d_1 = 0,\quad
      d_2 = 1,\quad
      d_k = d_{k-2} + d_{k-3} \quad (k \geq 3).
    \end{align*}
  \end{enumerate}
\end{corollary}

\bibliographystyle{amsalpha}
\bibliography{references}
\end{document}